\documentclass[11pt]{amsart}
\usepackage[margin=1.1in]{geometry}
\usepackage{amssymb,mathtools,booktabs,enumitem}
\usepackage{xcolor}
\usepackage{tikz}
\usepackage[colorlinks=true,linkcolor=blue!50!black,citecolor=blue!50!black,urlcolor=blue!50!black]{hyperref}

\newtheorem{theorem}{Theorem}[section]
\newtheorem{lemma}[theorem]{Lemma}
\newtheorem{proposition}[theorem]{Proposition}
\newtheorem{corollary}[theorem]{Corollary}
\theoremstyle{remark}
\newtheorem{remark}[theorem]{Remark}

\newcommand{\rk}{\operatorname{rk}}
\newcommand{\ind}{\mathbf 1}
\newcommand{\PP}{\mathbb P}
\newcommand{\EE}{\mathbb E}

\newcommand{\gain}{\operatorname{gain}}
\newcommand{\eps}{\varepsilon}
\newcommand{\defi}{\operatorname{def}}
\newcommand{\adefi}{\overline{\operatorname{def}}}

\title{Counting antichains in $[t]^n$ by flux, for large $t$}
\hypersetup{pdftitle={Counting antichains in [t]\^{}n by flux, for large t}}
\author{Rotem Ashkenazi}
\email{rotem4997@gmail.com}
\date{}

\begin{document}

\begin{abstract}
Let $\alpha([t]^n)$ be the number of antichains in $[t]^n=\{0,\dots,t-1\}^n$ with the coordinatewise order, and $\ell$ the size of a largest one. We prove that $\log_2\alpha([t]^n)=(1+2^{-\Theta(n)})\ell$ if $t\ge e^{\theta n}$ with $\theta>0$ fixed. Falgas-Ravry, R\"aty and Tomon suggested this for all $t$. It was known for $t\le cn/(\log n)^4$, by work of Korshunov, of Jenssen, Park and Sarantis, and, in a recent preprint, of the author. The range in between was open when this paper was first posted; since then Aquila has given a proof for all $t$ and all large $n$, in an unrefereed manuscript that uses a form of the flow constructed here. We also show that the relative error is $O((\log n)^2/n)$ for all $n,t\ge2$, which improved by a factor $\log n$ the best bound known when this paper was first posted, and for $t\ge e^{\theta n}$ we describe the size and the average shape of a typical antichain.

Antichains correspond to down-sets. We fix a flow on $[t]^n$ for which at most $\ell$ units leave any down-set, and show that few down-sets have a small outflow. This needs a normalized matching flow whose weights near the middle are $O(1/n)$, uniformly in $t$, which we obtain by repeatedly halving the set of coordinates. The same flow gives a supersaturation theorem of the form proposed by Noel, Scott and Sudakov, with constants independent of $t$.
\end{abstract}

\maketitle

\section{Introduction}\label{sec:intro}

\subsection{Background}
An antichain in a partially ordered set is a set of pairwise incomparable elements. For integers
$t\ge2$ and $n\ge1$, let $[t]^n=\{0,\dots,t-1\}^n$ with the coordinatewise order, and let
$\alpha([t]^n)$ be the number of antichains of $[t]^n$. The poset $[t]^n$ is graded by
$\rk(x)=x_1+\dots+x_n$, and its \emph{layers} are the sets of all elements of a given rank. We write $\ell(t,n)$ for the size of a largest layer, which is
\[
\ell(t,n)=\#\{x\in[t]^n:\rk(x)=\lfloor(t-1)n/2\rfloor\}.
\]
By a theorem of de Bruijn, van Ebbenhorst Tengbergen and Kruyswijk~\cite{dBvETK51} this is also the size of a largest antichain. Anderson~\cite{And67} showed that $\ell(t,n)=(1+o(1))\sqrt{6/(\pi(t^2-1)n)}\,t^n$ as $n\to\infty$, uniformly in $t$; see also~\cite[Lemma~2.4]{FRT26}.
Every subset of a layer is an antichain, so $\log_2\alpha([t]^n)\ge\ell(t,n)$, and the question is how close to equality this is.

We show that for $t\ge e^{\theta n}$ the relative error is exponentially small in $n$, which is best possible up to the constant in the exponent (Theorem~\ref{thm:exp}). This was known only for $t$ up to $n$ divided by a power of $\log n$; for larger $t$ the best error term was $C(\log n)^3/n$. For $t\ge e^{\theta n}$ the proof uses no containers: we fix a flow for which at most $\ell(t,n)$ units leave any down-set, and count the down-sets according to the amount that leaves them.

The case $t=2$ is Dedekind's problem of counting monotone Boolean functions; the history below is described in~\cite[\S1]{JMP26}, \cite[\S1]{Par26} and Korshunov's survey~\cite[\S1.1]{Kor03}. Kleitman~\cite{Kle69}
proved that $\log_2\alpha([2]^n)=(1+o(1))\binom n{\lfloor n/2\rfloor}$, and Kleitman and Markowsky~\cite{KM75} improved the error term to $O(\log n/n)$; there are later proofs of such bounds, some with a weaker error term, with entropy by Pippenger~\cite{Pip99} and Kahn~\cite{Kah02}, and with containers by Balogh, Treglown and Wagner~\cite{BTW16}. Korshunov~\cite{Kor81} determined $\alpha([2]^n)$ itself up to a factor $1+o(1)$ (see~\cite[Theorem~1.1]{Kor03}). Sapozhenko~\cite[Theorem~4]{Sap89} gave a shorter proof with graph containers, a method that goes back to Kleitman and Winston~\cite{KW82} (see~\cite[\S1]{BTW16}), and
Jenssen, Malekshahian and Park~\cite{JMP26} recently obtained an asymptotic expansion.

For general $t$ the antichains of $[t]^n$ correspond to the $(n-1)$-dimensional partitions that fit in a box of side $t$, and $\alpha([t]^n)+1$ is a Ramsey number for monotone paths, in which large $t$ is the natural regime; see~\eqref{eq:MS}.
Moshkovitz and Shapira proved that $\log_2\alpha([t]^n)\le2t^{n-1}$, which exceeds $\ell(t,n)$ by a factor of order $\sqrt n$, and asked whether $\ell(t,n)$ is the right order, and even the
right constant, as $n\to\infty$~\cite[concluding remarks]{MS14}. For fixed $t$ the answer is yes, and was stated by Alekseev in 1973: he determined the logarithm of the number of order-preserving maps from $S^n$ to $S$ asymptotically for every fixed finite poset $S$ with at least one relation~\cite[Theorem~5]{Ale73}, and stated without details that a similar result holds for maps from $S_1^n$ to $S_2$; the case $S_1=[t]$, $S_2=\{0,1\}$ gives $\log_2\alpha([t]^n)=(1+o(1))\,\ell(t,n)$. After later results for $t$ fixed or small compared with $n$~\cite{CCT12,NSS18,PZ24,PST25}, and a bound of Tsai~\cite{Tsa19} for all $t$ with an additional factor $\log_2(t+1)$ (see~\cite[Theorem~1.2]{PST25}), Falgas-Ravry, R\"aty and Tomon~\cite[Theorem~1.1]{FRT26} answered the question for all $t$: they proved that
\begin{equation}\label{eq:FRT}
\log_2\alpha([t]^n)\le\Bigl(1+C\,\frac{(\log n)^3}{n}\Bigr)\ell(t,n)\qquad\text{for all }n,t\ge2 ,
\end{equation}
and showed that $\log_2\alpha([t]^n)\ge(1+2^{-2n-2})\,\ell(t,n)$ for $t\ge5$ and $n$ sufficiently large~\cite[Claim~7.1]{FRT26}. They suggested that the lower bound is closer to the truth, that is, that
$\log_2\alpha([t]^n)=(1+2^{-\Theta(n)})\,\ell(t,n)$, and wrote that such a result, ``if true, is well beyond the methods of our paper''~\cite[\S7]{FRT26}; see also Park's survey~\cite[\S6.2]{Par26}.

For $t=2$ this form follows from Korshunov's theorem, and for $t=3$ it was confirmed by Jenssen, Park and Sarantis~\cite{JPS}, who determined $\alpha([3]^n)$ asymptotically. In the preprint~\cite[Corollary~1.4]{Ash} we proved it
for $3\le t\le n/(C_0(\log n)^4)$, where $C_0$ is an absolute constant. There $\alpha([t]^n)$ itself is determined up to a factor $1+o(1)$, with graph containers and the cluster expansion, but the method does not reach $t$ of order $n$. Here we treat $\log_2\alpha([t]^n)$ for large $t$, and the main arguments are different. No proof below depends on~\cite{Ash} or uses a result of~\cite{FRT26}.

\subsection{Main results}
Throughout, $c$ and $C$ denote positive absolute constants, which may change from one occurrence to the
next. Constants with an index are fixed within a statement and its proof; $c_*$, $C_0$ and $C_1$ keep their values throughout.

\begin{theorem}\label{thm:exp}
\begin{enumerate}[label=\textup{(\roman*)},leftmargin=2.2em]
\item For every $\theta>0$ there are $c_\theta>0$ and $n_\theta$ such that for all $n\ge n_\theta$ and $t\ge e^{\theta n}$
\[
2^{-n-1}\le\frac{\log_2\alpha([t]^n)}{\ell(t,n)}-1\le e^{-c_\theta n}.
\]
\item For every $n\ge2$,
\[
2^{-n}\le\liminf_{t\to\infty}\frac{\log_2\alpha([t]^n)}{\ell(t,n)}-1\le
\limsup_{t\to\infty}\frac{\log_2\alpha([t]^n)}{\ell(t,n)}-1\le Ce^{-cn}.
\]
\end{enumerate}
\end{theorem}

So for $t\ge e^{\theta n}$ the lower bound
of Falgas-Ravry, R\"aty and Tomon is optimal up to the constant in the exponent. Part (ii) concerns the growth constant $\lambda_n=\lim_{t\to\infty}t^{-(n-1)}\log_2\alpha([t]^n)$ of $(n-1)$-dimensional partitions in a box. The obvious lower bound for it is $f_n=\lim_{t\to\infty}t^{-(n-1)}\ell(t,n)$, the density at $n/2$ of a sum of $n$ independent uniform variables on $[0,1]$, and part (ii) says that
\begin{equation}\label{eq:growth}
\lambda_n=\bigl(1+2^{-\Theta(n)}\bigr)f_n\qquad\text{as }n\to\infty ;
\end{equation}
see Section~\ref{sec:limit}. So for large $n$ the growth constant of $(n-1)$-dimensional partitions is given by an explicit density up to a relative error that is exponentially small in $n$, and by Theorem~\ref{thm:flat} below a typical partition is then flat up to an exponentially small proportion. The constants are not computed, and the exponential rate that we obtain is very small (Section~\ref{sec:limit}), so the upper bound in Theorem~\ref{thm:exp} and the statement about typical partitions say nothing in low dimension. The lower bounds in Theorem~\ref{thm:exp} are essentially known; see~\cite[Claim~7.1]{FRT26} and, for all $n,t\ge3$, the text after Corollary~1.4 in~\cite{Ash}.

The upper bounds follow from the following estimate for all $n$ and $t$.

\begin{theorem}\label{thm:main}
There are absolute constants $c_*,C>0$ such that for all $n,t\ge2$
\[
\log_2\alpha([t]^n)\le\bigl(1+C\,E(n,t)\bigr)\,\ell(t,n),\qquad\text{where }
E(n,t)=e^{-c_*n}+n^{3/2}\,t^{-1/3}.
\]
\end{theorem}

The constant $c_*$ is small and we have not computed it, so the bound is nontrivial only for large $n$. We do not believe that the exponents $\frac32$ and $\frac13$ are sharp. Theorem~\ref{thm:exp} has also been formalized in Lean, by a partly different proof, together with a weaker form of Theorem~\ref{thm:main} that suffices for it; see Section~\ref{sec:lean}.

For the proof we count down-sets. A \emph{down-set} is a subset that contains with each element all smaller ones. An antichain corresponds to the down-set that it generates, so
$\alpha([t]^n)$ is the number of down-sets. Let every element except the top one send one unit of flow to the elements just above it, in such a way that all elements of a layer receive the same amount. The \emph{flux} of a down-set $F$ is the amount of flow that leaves it. It is at most $\ell(t,n)$ for every $F$, by~\eqref{eq:fluxintro} below. Hence
\begin{equation}\label{eq:mech}
\alpha([t]^n)\,2^{-(1+\eta)\ell(t,n)}\le\sum_F2^{-(1+\eta)\operatorname{flux}(F)}\qquad(\eta\ge0),
\end{equation}
and it is enough to find a flow for which the right-hand side is small, that is, for which few down-sets have a small flux.

For $t<n^{9/2}$ the theorem only says that $\log_2\alpha([t]^n)\le C\ell(t,n)$. This bound is due to Falgas-Ravry, R\"aty and Tomon~\cite[Theorem~2.1]{FRT26}, who gave a short proof with chain partitions; here it follows from the container argument in Section~\ref{sec:cont}.

If the new flow replaces that of~\cite{FRT26} in the container argument there, the error term in~\eqref{eq:FRT} improves by a factor $\log n$.

\begin{corollary}\label{cor:allt}
There is an absolute constant $C$ such that for all $n,t\ge2$
\[
\log_2\alpha([t]^n)\le\Bigl(1+C\,\frac{(\log n)^2}n\Bigr)\ell(t,n).
\]
\end{corollary}

For $t$ between about $n/(\log n)^4$ and about $n^{15/2}$ this is the best bound that we obtain. For smaller $t$ the bound of~\cite{Ash} is much stronger, and for larger $t$ Theorem~\ref{thm:main} is. Table~\ref{tab:range} collects the bounds. If $t$ is larger than $n/(C_0(\log n)^4)$ but only $e^{o(n)}$, then our results do not give
$\log_2\alpha([t]^n)=(1+2^{-\Theta(n)})\,\ell(t,n)$. After the first version of this paper, Aquila~\cite[Theorem~1]{Aqu} gave a proof of this for all $t\ge2$ and $n\ge n_0$, in an unrefereed manuscript. It combines a form of Theorem~\ref{thm:flow} for a narrower range of ranks, which is formalized in Lean for $t\ge3$ (Section~\ref{sec:lean}), with a new upper bound for the number of independent sets in subgraphs of $\mathbb Z^n$. We do not use it here. Section~\ref{sec:middle} explains which steps of our proof need exponentially large $t$.

\begin{table}[ht]
\centering\footnotesize
\caption{Upper bounds for $\log_2\alpha([t]^n)/\ell(t,n)-1$, for large $n$. The lower bound $2^{-n-1}$ holds for all $n,t\ge2$; see~\eqref{eq:lower}. The table does not include the later bound $2^{-cn}$ of Aquila~\cite{Aqu} for all $t\ge2$ and $n\ge n_0$.}\label{tab:range}
\begin{tabular}{@{}lll@{}}
\toprule
Range of $t$ & Known before & This paper\\
\midrule
$t=2$ & $2^{-n/2+O(\log n)}$, Korshunov~\cite{Kor81} & \\
$t=3$ & $O(2^{-0.648n})$, Jenssen, Park and Sarantis~\cite[Theorem~1.2]{JPS} & \\
$4\le t\le n/(C_0(\log n)^4)$ & $2^{-n/2+O(\log n)}$, \cite[Corollary~1.4]{Ash} & \\
\addlinespace
$n/(C_0(\log n)^4)<t\le n^{15/2}$ & $C(\log n)^3/n$, Falgas-Ravry, R\"aty and Tomon~\cite{FRT26} & $C(\log n)^2/n$\\
$t=n^a$, $a>15/2$ fixed & the same & $Cn^{-(2a-9)/6}$\\
$t\ge e^{n^\eps}$, $0<\eps<1$ fixed & the same & $e^{-c_\eps n^\eps}$\\
$t\ge e^{\theta n}$, $\theta>0$ fixed & the same & $e^{-c_\theta n}$\\
\bottomrule
\end{tabular}
\end{table}

The results can be restated for the Ramsey numbers of Fox, Pach, Sudakov and Suk~\cite{FPSS12}. Let $N_3(n,t)$ be the least $N$ such that every coloring of the triples of $\{1,\dots,N\}$ with $n$ colors contains a
monochromatic monotone path with $t$ edges, that is, vertices $v_1<\dots<v_{t+2}$ all of whose consecutive triples
$\{v_i,v_{i+1},v_{i+2}\}$ have the same color.
Moshkovitz and Shapira~\cite{MS14} proved that
\begin{equation}\label{eq:MS}
N_3(n,t)=\alpha([t]^n)+1 ;
\end{equation}
Milans, Stolee and West~\cite{MSW15} also gave a proof. So $\log_2N_3(n,t)=(1+2^{-\Theta(n)})\,\ell(t,n)$ for $t\ge e^{\theta n}$, where the implied constants depend on $\theta$. This sharpens~\cite[Theorem~1.3]{FRT26}, where the factor is $1+o(1)$.

The method also shows what a typical down-set looks like. By the bijection above, a random down-set is the same as a random antichain. Let
\[
H=\{x\in[t]^n:\rk(x)\le(t-1)n/2\}
\]
be the lower half of the grid.

\begin{theorem}\label{thm:flat}
There are absolute constants $c,C>0$ such that the following holds for all $n,t\ge2$, with $E(n,t)$ as in Theorem~\ref{thm:main}. If $F$ is a uniformly random down-set of $[t]^n$ and $\rho\ge C\,E(n,t)^{1/2}$, then
\[
\PP\bigl(|F\mathbin\triangle H|\ge\rho\,t^n\bigr)\le2^{-c\rho^2\ell(t,n)} .
\]
In particular, for every $\theta>0$ there are $c_\theta>0$ and $n_\theta$ such that for $n\ge n_\theta$ and $t\ge e^{\theta n}$ we have
$|F\mathbin\triangle H|\le e^{-c_\theta n}t^n$ with probability at least $1-2^{-\sqrt{\ell(t,n)}}$.
\end{theorem}

So when $n$ is large and $t$ is at least a large enough power of $n$, the boundary of a typical down-set is almost flat on average. The theorem does not rule out that a few elements of the boundary are far from the middle layer.
For $3\le t\le n/(C_0(\log n)^4)$ much more is true: almost all antichains lie in the three or four central layers~\cite[Theorem~7.4]{Ash}, see~\cite[Theorem~1.3]{JPS} for $t=3$ and, for $t=2$, Korshunov~\cite{Kor81} (see~\cite[\S1.2]{Kor03}) and Sapozhenko~\cite{Sap89}, whose result is described, for even $n$, in~\cite[Theorem~1.4]{Par26}. For fixed $n$ and $t\to\infty$ the theorem says that the limit shape of a random down-set is, for large $n$, exponentially close to the lower half of the cube; see Section~\ref{sec:shape}.

The method also gives the size of a typical antichain, and the number of antichains of a given size. Let $\mathcal H(\beta)=-\beta\log_2\beta-(1-\beta)\log_2(1-\beta)$ be the binary entropy function.

\begin{theorem}\label{thm:size}
\begin{enumerate}[label=\textup{(\roman*)},leftmargin=2.2em]
\item There are absolute constants $c,C>0$ such that for all $n,t\ge2$, with $E(n,t)$ as in Theorem~\ref{thm:main}, the following holds. If $I$ is a uniformly random antichain of $[t]^n$ and $\rho\ge C\,E(n,t)^{1/2}$, then
\[
\PP\bigl(\bigl||I|-\tfrac12\ell(t,n)\bigr|\ge\rho\,\ell(t,n)\bigr)\le2^{-c\rho^2\ell(t,n)} .
\]
\item For every $\theta\in(0,\frac12)$ there are $c_\theta>0$ and $n_\theta$ such that for all $n\ge n_\theta$, all $t\ge e^{\theta n}$ and all integers $s$ with $\theta\le s/\ell(t,n)\le1-\theta$ the number of antichains of $[t]^n$ with $s$ elements is
\[
2^{(\mathcal H(s/\ell(t,n))+\xi)\,\ell(t,n)}\qquad\text{with }|\xi|\le e^{-c_\theta n}.
\]
\end{enumerate}
\end{theorem}

So on this scale the antichains with $s$ elements are as numerous as the $s$-element subsets of a middle layer. Earlier results of this kind are due to Korshunov and Shmulevich~\cite{KS02} and Jenssen, Malekshahian and Park~\cite{JMP26} for $t=2$, and to Falgas-Ravry, R\"aty and Tomon~\cite[Theorem~2.2]{FRT26}; see Section~\ref{sec:size}.

\subsection{The flux inequality and two ingredients}\label{sec:ingredients}
For a down-set $F\subseteq[t]^n$ let
\[
\partial F=\{(x,i):x\in F,\ x+e_i\in[t]^n\setminus F\}
\]
be its set of boundary edges, where $e_i$ is the $i$-th unit vector, and let $N_n(j)$ be the number of elements of rank $j$. A \emph{normalized matching flow} on $[t]^n$ consists of weights $W_i(x)\ge0$ on the
edges $(x,x+e_i)$, with $W_i(x)=0$ if $x_i=t-1$, such that
\begin{align}
\sum_iW_i(x)&=1&&\text{for }x\ne(t-1,\dots,t-1),\label{eq:out}\\
\sum_{i:\,y_i\ge1}W_i(y-e_i)&=\frac{N_n(\rk(y)-1)}{N_n(\rk(y))}&&\text{for }y\ne0.\label{eq:in}
\end{align}
So every element except the top one sends out weight $1$, and all elements of a layer receive the same weight. The flux of $F$ is the total weight of its boundary edges. An edge that enters an element of $F$ starts in $F$, so the flux is the sum over $y\in F$ of the weight that leaves $y$ minus the weight that enters $y$. By~\eqref{eq:out} and~\eqref{eq:in} this difference is
$1-N_n(j-1)/N_n(j)$ for $\rk(y)=j$ (and smaller if $y$ is the top element). With $N_n(-1)=0$, it is nonnegative for $j\le(t-1)n/2$ and at most $0$ for larger $j$. Hence
\begin{equation}\label{eq:fluxintro}
\operatorname{flux}(F)=\sum_{(x,i)\in\partial F}W_i(x)\le\sum_{j\le(t-1)n/2}(N_n(j)-N_n(j-1))=\ell(t,n)
\end{equation}
for every down-set $F$, with equality for $F=H$. So if the right-hand side of~\eqref{eq:mech} is at most $2^A$, then
$\log_2\alpha([t]^n)\le(1+\eta)\ell(t,n)+A$. This leaves two questions: how many down-sets have a small flux, and which flow to use. The constant weights $\frac1n$ are not a normalized matching flow, and they would not do for large $t$: the down-set $\{x:\min_ix_i=0\}$ has $n(t-1)^{n-1}$ boundary edges, so it would have flux $(t-1)^{n-1}$, which is larger than $\ell(t,n)$ by a factor of order $\sqrt n$.

For the first question we shall cut the grid into small cubes and replace the flow by constant weights in each. The model case is a cube $[m]^k$ with all weights equal to $1/k$, where the flux becomes $|\partial F|/k$. The first ingredient treats this case.

\begin{theorem}\label{thm:B}
There are absolute constants $c,C,C_2>0$ and numbers $0<\eta_k\le Ce^{-ck}$, $k\ge3$, such that for all $k\ge3$ and $m\ge1$
\[
\sum_{F}2^{-(1+\eta_k)|\partial F|/k}\le2^{J(k,m)},\qquad\text{where }J(k,m)=C_2km^{k-2}
\]
and the sum is over all down-sets $F$ of $[m]^k$.
\end{theorem}

So at most $2^{(1+\eta_k)s+J(k,m)}$ down-sets have $|\partial F|/k\le s$. The error $J(k,m)$ is of lower order than the size of a middle layer of $[m]^k$, which is of order $m^{k-1}/\sqrt k$, if $k^{3/2}$ is much smaller than $m$. This is one source of the condition on $t$ in our results; see Idea 4 in Section~\ref{sec:ideas}. The constant $1+\eta_k$ cannot be replaced by a number smaller than $1$.
Indeed, let $F$ consist of the elements below a layer in the middle of $[m]^k$ together with any subset of that layer. Each element of the layer has at most $k$ upper and at most $k$ lower neighbours, so $|\partial F|/k$ is at most the size of the layer, and the number of such $F$ is $2$ to the power of this size.

Theorem~\ref{cor:B} extends this in two ways. It covers constant weights on $[m]^n$ that are at most $1/k$ and sum to $1$. It also allows a factor $y^{|\max F|}$, where $\max F$ is the antichain of the maximal elements of $F$; then $1+y$ takes the place of the base $2$, and this gives Theorem~\ref{thm:size}.

The second question is which flow to use. With constant weights at most $1/k$ the loss $\eta_k$ is exponentially small in $k$. To make it exponentially small in $n$ we need weights $O(1/n)$ near the middle; the rest of the grid meets few lines and can be treated crudely.

Normalized matching flows exist by a theorem of Kleitman~\cite[Theorem~1]{Kle74} and the normalized matching property of $[t]^n$, which is due to Anderson~\cite{And68} (see~\cite[Lemma~2.5]{FRT26}). This property also follows from a product theorem for posets with log-concave layer sizes, which Kleitman~\cite[p.~81]{Kle74} attributes to Graham and Harper and, independently, to Hsieh and Kleitman~\cite{HK73}. Harper~\cite{Har74} constructed the flows on such products; his method is described in~\cite[Section~4.1]{FRT26}. Falgas-Ravry, R\"aty and Tomon~\cite[Section~4]{FRT26} applied it to $[t]^n$ one coordinate at a time, averaged the result over all orders of the coordinates, and obtained weights $O(\log n/n)$ near the middle for
$n$ sufficiently large~\cite[Lemma~4.7]{FRT26}. Pohoata and Zakharov~\cite{PZ24} used, below the middle layer, explicit weights proportional to $(x_i+1)(t-1-x_i)$. These are $O(1/n)$ for typical $x$, but the elements of a layer do not receive equal weight, and if $t\ge2n$, a single edge near the middle can carry more than half of what leaves its lower end. We remove the logarithm and allow all ranks in the middle half; the constant is again independent of~$t$.

\begin{theorem}\label{thm:flow}
There is an absolute constant $C_1$ such that for all $n\ge1$ and $t\ge2$ there is a normalized matching flow $W$ on $[t]^n$ with
\[
W_i(x)\le\frac{C_1}n\qquad\text{for all }i\text{ and all }x\text{ with }\tfrac14(t-1)n\le\rk(x)\le\tfrac34(t-1)n .
\]
\end{theorem}

The order $1/n$ is best possible because the $n$ weights leaving $x$ sum to $1$. For $t=2$ the theorem is immediate, since the uniform flow $W_i(x)=1/(n-\rk(x))$, $x_i=0$, has weights at most $4/n$ in this range. That a flow with this upper bound, and in addition a lower bound of order $1/(tn)$, would be useful was noted in~\cite[Section~9.1]{Ash}; we prove no lower bound here. The present paper and~\cite{Ash} share the use of Harper's flows averaged over the orders of the coordinates, the tilting method for layer sizes, and the simple argument for the lower bound.

\subsection{Overview of the proof}\label{sec:ideas}
We describe the main ideas in turn, each next to the earlier work it builds on.

\emph{Idea 1: the flux of a flow as a cost.} We use the flow itself to measure a down-set, through~\eqref{eq:fluxintro}. A down-set far from $H$ has a flux that is noticeably smaller than $\ell(t,n)$, and this gives Theorem~\ref{thm:flat}. Before, weighted matchings and normalized matching flows were used to prove supersaturation and to build containers~\cite{PZ24,FRT26,Ash}, in a line of work that includes~\cite{BTW16,NSS18}. For $t=2$ and constant weights the argument for~\eqref{eq:fluxintro} is the well-known proof that the majority function
has the largest total influence among monotone Boolean functions~\cite[Theorem~2.33]{ODo14}.

\emph{Idea 2: counting down-sets by their boundary.} In Theorem~\ref{thm:B} we write $F$ as a height function $h$ on $[m]^{k-1}$ and sum it out one layer at a time. The new point is how the cost $|\partial F|/k$ is divided. It is the average, over the $k$ choices of the direction of the height, of a cost in which the edges in that direction have total weight $\frac14$ and those in the other $k-1$ directions share the weight $\frac34$; by H\"older's inequality it is enough to treat one choice.

We sum over the heights on one layer of the base $[m]^{k-1}$ at a time, in increasing order of rank, so the heights on all higher layers are fixed. Let $b(w)$ be the largest of the heights $h(w+e_i)$ just above $w$; then $h(w)\ge b(w)$. We take the $k-1$ points $w=u+e_i$ above a point $u$ together. Let $M=b(u)$ be their largest height and $j_{u,w}=M-b(w)$ the \emph{drop} of $w$ in the group of $u$. Then $h(w)$ has at most $j_{u,w}+1$ possible values.

What does $w$ pay? The cost is
\[
\tfrac14\#\{w:0<h(w)<m\}+\tfrac34\cdot\tfrac1{k-1}\sum_{i<k}\ \sum_{w:\,w+e_i\in[m]^{k-1}}\bigl(h(w)-h(w+e_i)\bigr).
\]
The inner sums telescope along lines, so up to terms at the walls of the box we may replace $h$ by $b$ in them. Away from the walls each $w$ lies in $k-1$ groups, one for each $u=w-e_i$, and $b(u)-b(w)$ is its drop $j_{u,w}$ in the group of $u$. If $M=0$ or $b(w)=m$, then $h(w)$ has only one possible value, the drop is $0$, and $w$ pays nothing in this group. We call the other pairs $(u,w)$ \emph{active}. Up to $O(km^{k-2})$ the cost is
\[
\frac1{k-1}\sum_{(u,w)\text{ active}}\Bigl(\tfrac14+\tfrac34\,j_{u,w}\Bigr).
\]
Thus in each group an active $w$ pays $\frac14+\frac34j$ for its at most $j+1$ values, where $j=j_{u,w}$, and this is enough because
\[
\tfrac14+\tfrac34j\ge\log_2(j+1)\qquad\text{for all integers }j\ge0,
\]
with equality only for $j=1$, the typical drop when $F$ is a half of the cube together with some elements of the next layer. The difference of the two sides is the \emph{gain} of the drop $j$. Finner's inequality allows us to sum over each group as if its points belonged to it alone.
For given heights above, the number $M$ determines all $k-1$ drops, so a group of active pairs contributes at most $\sum_M\prod_w2^{-\gain(j_{u,w})}$. By the inequality between the arithmetic and geometric means this is at most $1+\sum_{j\ne1}2^{-(k-1)\gain(j)}=1+O(e^{-ck})$, and this is why $\eta_k$ is exponentially small. The uneven division is essential: with weight $1/k$ in every direction the drop $j=0$ would have gain only $1/k$, and we would get only $\eta_k=O(1/k)$.

Theorem~\ref{thm:B} belongs to a line of entropy bounds for independent sets, graph homomorphisms and antichains by Pippenger~\cite{Pip99},
Kahn~\cite{Kah01,Kah02} (see~\cite[Theorem~1.1]{GT04} and~\cite[Theorem~2.4]{CCT12}), Galvin and Tetali~\cite{GT04}, Carroll, Cooper and Tetali~\cite{CCT12} and Park, Sarantis and Tetali~\cite{PST25}; for integer-valued height functions on the cube see Galvin~\cite{Gal03} and the work of Kahn described there. Lubetzky and Zhao~\cite{LZ15} showed that in the inequality of~\cite{Kah01,GT04} entropy can be replaced by Finner's generalization of H\"older's inequality~\cite{Fin92}, which they state and prove as~\cite[Theorem~3.1]{LZ15}, and we use it in the same role.

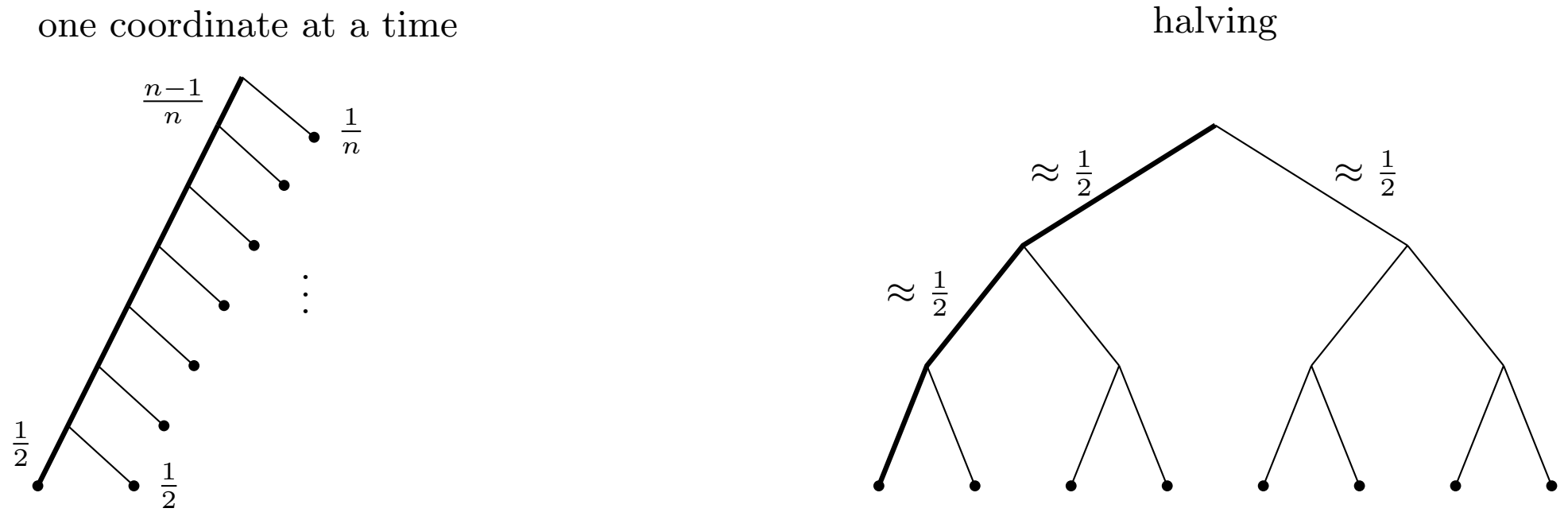
\begin{figure}[ht]
\centering
\begin{tikzpicture}[x=1cm,y=1cm,font=\footnotesize]
\begin{scope}
\node at (1.75,3.85) {one coordinate at a time};
\draw[very thick] (0,0)--(1.5,3);
\foreach \i in {1,...,6}{\draw ({\i*0.25-0.25+0.25},{\i*0.5})--({\i*0.25+0.55},{\i*0.5-0.5}); \fill ({\i*0.25+0.55},{\i*0.5-0.5}) circle (1.3pt);}
\draw[very thick] (1.5,3)--(1.7,3.4); \draw (1.7,3.4)--(2.3,2.9); \fill (2.3,2.9) circle (1.3pt);
\fill (0,0) circle (1.3pt);
\node[right] at (2.35,2.95) {$\frac1n$};
\node[left] at (1.55,3.2) {$\frac{n-1}n$};
\node[right] at (2.05,1.7) {$\vdots$};
\node[right] at (0.85,0) {$\frac12$};
\node[left] at (0.1,0.35) {$\frac12$};
\end{scope}
\begin{scope}[xshift=7cm]
\node at (2.8,3.85) {halving};
\draw (2.8,3)--(4.4,2); \draw[very thick] (2.8,3)--(1.2,2)--(0.4,1)--(0,0);
\foreach \x in {1.2,4.4}{\draw (\x,2)--({\x-0.8},1) (\x,2)--({\x+0.8},1);}
\foreach \x in {0.4,2,3.6,5.2}{\draw (\x,1)--({\x-0.4},0) (\x,1)--({\x+0.4},0); \fill ({\x-0.4},0) circle (1.3pt); \fill ({\x+0.4},0) circle (1.3pt);}
\node[left] at (1.95,2.6) {$\approx\frac12$};
\node[right] at (3.65,2.6) {$\approx\frac12$};
\node[left] at (0.75,1.6) {$\approx\frac12$};
\end{scope}
\end{tikzpicture}
\caption{Two ways to build a flow on $[t]^n$ from flows on smaller products; leaves are coordinates, and the weight of a coordinate is the product of the
shares on its path to the root, such as the thick one. With shares proportional to size both trees give the weight $\frac1n$. On the left the labels are these proportional shares; the true share at each step depends on the value of the one coordinate added there and need not be close to its label. On the right the true shares are close to $\frac12$ for large blocks, and a path has only about $\log_2n$ factors.}\label{fig:tree}
\end{figure}

\emph{Idea 3: halving instead of adding one coordinate.} This idea gives the flow with weights $O(1/n)$.
In Harper's construction each factor of a product receives a \emph{share} of the flow that leaves an element, which depends only on the ranks of the two parts of the element, and the weight of a coordinate is the product of the shares on its path in the tree of Figure~\ref{fig:tree}. If every share were proportional to the size of the block, any tree would give weights exactly $1/n$. But the share of a single coordinate $i$ against a large block depends on the value $x_i$,
and so it need not be close to its proportional value. When the coordinates are added one at a time, as in~\cite{FRT26}, a path contains up to $n-1$ such shares. The argument there keeps the share $O(1/s)$ that a coordinate receives when it is added at step $s$, bounds the later factors by $1$, and so gets $O(\log n/n)$ on average over $s$.

We split the set of coordinates into two halves instead, and then each half into halves, and so on, and again average over the orders of the coordinates. Now a path has only about $\log_2n$ factors. The averages of $x_i$ over the two halves of a large block are close to each other for a typical order, so each half receives a share close to $\frac12$ (Lemma~\ref{lem:half}). The error at a block of size $s$ is typically $O(s^{-1/2})$, and the sizes double towards the root, so the errors along a path have a bounded sum.

\emph{Idea 4: from local to global.} The flow is not constant, so we cut the grid into $K^n$ cubes and use constant weights in each. Subdivision into small cells in which a local quantity is replaced by a constant is standard in proofs of variational principles for random surfaces~\cite{CKP01,She05}; here it is done for a flow, with errors that are controlled uniformly in $n$. Theorem~\ref{thm:flow} bounds the weights but does not say how they vary with $x$. The weights at neighbouring points may be very different, so we first average the flow over all translations in a box of side about $\delta t$, inside a slightly larger grid. Here $K$ and $\delta$ are parameters that we choose at the end. Two points of the same cube differ by at most $t/K$ in each coordinate, which is a proportion $1/(\delta K)$ of the side of the box. So their boxes agree up to a proportion of about $n/(\delta K)$. Hence for each cube there is one constant vector of weights that is at most $1+O(n/(\delta K))$ times the averaged weights at every point of the cube.

In the cubes far from the middle layer we simply use the weights $1/n$. A down-set has at most one boundary edge on each line parallel to an axis, and only an exponentially small proportion of these lines meet such cubes, so this adds at most $e^{-cn}\ell(t,n)$ to the cost. Edges between different cubes are dropped, which only lowers the cost. So the costs of the pieces of $F$ in all cubes add up to at most $\ell(t,n)$, up to these errors. A down-set \emph{crosses} a cube
if it contains some but not all of its elements. On each diagonal line of cubes at most one is crossed, so at most $nK^{n-1}$ cubes are crossed, and only these have a cost. We apply Theorem~\ref{cor:B} in each crossed cube and multiply the bounds (Proposition~\ref{prop:param}).

There are three main errors. Enlarging the grid by a factor $1+\delta$ multiplies $\ell$ by about $(1+\delta)^n$, an error $n\delta$. The averaged flow varies in a cube, as just described, which gives an error $n/(\delta K)$. The at most $nK^{n-1}$ crossed cubes contribute $O(n(t/K)^{n-2})$ each to the exponent, which relative to $\ell$ is an error $n^{5/2}K/t$. The product of these three errors is $n^{9/2}/t$ for every choice of $\delta$ and $K$, so the best choice makes each of them about $(n^{9/2}/t)^{1/3}=n^{3/2}t^{-1/3}$, the second term of $E(n,t)$. The term $e^{-c_*n}$ comes from $\eta_k$ and from the distant cubes.

\subsection{Applications of the flow}\label{sec:applications}
Let $\operatorname{comp}(S)$ be the number of pairs $x<y$ in $S\subseteq[t]^n$. Noel, Scott and Sudakov~\cite[Conjecture~7.2]{NSS18} proposed, as a weak form of their Conjecture~7.1 (which is false for $t\ge3$~\cite{BPW20}), that for fixed $t$ and $k$ there is $c_{t,k}>0$ such that $\operatorname{comp}(S)\ge c_{t,k}\,n^k(|S|-k\,\ell(t,n))$ for all $n$ and $S$. The flow of Theorem~\ref{thm:flow} gives this with a constant that does not depend on $t$.

\begin{theorem}\label{thm:supersat}
For every integer $k\ge1$ there is $c_k>0$ such that for all $n,t\ge2$ and all $S\subseteq[t]^n$
\[
\operatorname{comp}(S)\ge c_k\,n^k\,\bigl(|S|-k\,\ell(t,n)\bigr).
\]
\end{theorem}

For $t=2$ this is contained in a theorem of Kleitman~\cite{Kle68} (see~\cite[Theorem~1.1]{BPW20}), and for $t=3$ and $n$ large in terms of $k$ in~\cite[Theorem~1.4]{NSS18}. For $k\ge2$ and fixed $t$ it can be deduced from a theorem of Pohoata and Zakharov~\cite{PZ24}; see Remark~\ref{rem:PZ}. For $k=1$ and fixed $t\ge4$ that theorem gives the bound only if $|S|-\ell(t,n)$ is at least of order $t\,\ell(t,n)/n$. Uniformly in $t$, Falgas-Ravry, R\"aty and Tomon~\cite[Lemma~5.5]{FRT26} proved for large $n$ that if $S$ lies near the middle and $|S|\ge(k+\lambda)\,\ell(t,n)$ with $\lambda>0$, then some element of $S$ is comparable to at least $c_{k,\lambda}(n/\log n)^k$ others. We have not found the full case $k=1$, $t\ge4$, or a bound of order $n^k$ that is uniform in $t$, in the literature.

The flow has two further applications. For $2\le t\le e^{cn}$ and $pn\to\infty$ the largest antichain in a $p$-random subset of $[t]^n$ has $(1+o(1))\,p\,\ell(t,n)$ elements with high probability, as was known for $t=2$~\cite{BMT14,CM16} and $t=3$~\cite{NSS18} (Corollary~\ref{cor:random}). And the number of symmetric chain decompositions of $[t]^n$ is at least $(cn)^{t^n}$, which improves a bound of Tomon~\cite{Tom25} and is sharp up to the constant $c$ (Corollary~\ref{cor:scd}).

\subsection{Organization}
Section~\ref{sec:prelim} collects notation, facts on layer sizes and the case of Finner's inequality that we use. Sections~\ref{sec:B} and~\ref{sec:flow} prove Theorems~\ref{thm:B} and~\ref{thm:flow}, independently of each other.
Section~\ref{sec:assembly} combines them and proves Theorems~\ref{thm:main} and~\ref{thm:exp}; for small $t$ it uses a bound from Section~\ref{sec:cont}, where Theorem~\ref{thm:supersat} and Corollaries~\ref{cor:allt} and~\ref{cor:random} are proved. Section~\ref{sec:flat} proves Theorems~\ref{thm:flat} and~\ref{thm:size} and Section~\ref{sec:scd} proves Corollary~\ref{cor:scd}. Section~\ref{sec:concl} discusses open questions and describes what has been formalized.

\section{Preliminaries}\label{sec:prelim}

\subsection{Notation}
We write $\log$ for the natural logarithm and $\log_2$ for the logarithm to base $2$. We write $\ind[\,\cdot\,]$ and $\ind_S$ for indicators. As in the introduction, $e_i$ is the $i$-th unit vector, and $\partial F$ is the set of boundary edges of a down-set $F$.

We write $q=t-1\ge1$. For $m\ge1$ and an integer $j$ let
\[
N_m(j)=\#\{x\in[t]^m:\rk(x)=j\},
\]
so that $\ell(t,n)=N_n(\lfloor qn/2\rfloor)$. The sequence $N_m$ is the $m$-fold convolution of $\ind_{\{0,\dots,q\}}$;
hence it is symmetric about $qm/2$, positive exactly on $\{0,\dots,qm\}$, and log-concave (\cite{And68}; see also~\cite[p.~81]{Kle74}; this also follows from~\cite[Theorem~4.1(a)]{SW14}, which says that convolution preserves log-concavity), so it is unimodal. We write $L_j$ for the set of elements of rank $j$ in $[t]^n$.

\subsection{Layer sizes}
The following bounds are uniform in $t$; compare Anderson's asymptotic formula~\cite{And67}.

\begin{lemma}\label{lem:sizes}
Let $n,t\ge2$ and let $s\ge0$ be an integer.
\begin{enumerate}[label=\textup{(\roman*)},leftmargin=2.2em]
\item $\ell(t,n)\ge c\,t^{n-1}/\sqrt n$, and $N_n(j)\le C\,t^{n-1}/\sqrt n$ for every $j$.
\item $|N_n(j+1)-N_n(j)|\le t^{n-2}$ for every $j$.
\item $\ell(t+s,n)\le\ell(t,n)+Cs\sqrt n\,(t+s)^{n-2}$.
\end{enumerate}
\end{lemma}

\begin{proof}
(i) If $x$ is uniform in $[t]^n$, then $\rk(x)$ has variance $n(t^2-1)/12$. By Chebyshev's inequality at least $\frac34t^n$ elements have rank within $(n(t^2-1)/3)^{1/2}$ of the mean, and there are at
most $Ct\sqrt n$ such ranks. This gives the lower bound. For the upper bound let $p$ be the largest probability of a value of $\rk(x)$, attained at $\nu$, and let $L=\lceil2/p\rceil$. The probability of the value $\nu+L$ is at most $p/2$, since otherwise,
by log-concavity, the $L+1$ values $\nu,\dots,\nu+L$ would have total probability more than $1$. Again by log-concavity, the value $\nu+j$ has probability at most $2^{-r}p$ for $j\ge rL$ and every integer $r\ge0$, and the same holds for $\nu-j$. Hence the variance of $\rk(x)$, which is at most $\EE(\rk(x)-\nu)^2$, is at most
$2\sum_{r\ge0}L\cdot2^{-r}p\cdot(r+1)^2L^2\le C/p^2$, since $L\le3/p$; that is, $p\le C/(t\sqrt n)$.

(ii) Splitting off one coordinate, $N_n(j+1)-N_n(j)=N_{n-1}(j+1)-N_{n-1}(j+1-t)$, and $0\le N_{n-1}\le t^{n-2}$.

(iii) An element of $[t+1]^n$ outside $[t]^n$ lies on one of the $n$ faces $x_i=t$. By (i), which is trivial for $n=1$, each face has at most $\ell(t+1,n-1)\le C(t+1)^{n-2}/\sqrt n$ elements of a given rank. So
$\ell(t+1,n)\le\ell(t,n)+C\sqrt n\,(t+1)^{n-2}$. Iterate $s$ times.
\end{proof}

We also use the bound of Moshkovitz and Shapira~\cite{MS14}
\begin{equation}\label{eq:trivial}
\log_2\alpha([t]^n)\le2t^{n-1}\qquad(n\ge2,\ t\ge1).
\end{equation}
It has a short proof: a down-set of $[t]^n$ is determined by its intersections with $t^{n-2}$ two-dimensional slices, and each slice has $\binom{2t}t\le4^t$ down-sets.

\subsection{A case of Finner's inequality}
We use the following special case of Finner's inequality~\cite[Theorem~2.1]{Fin92}, which is~\cite[Theorem~3.1]{LZ15}; it can also be deduced from Shearer's inequality~\cite[p.~33]{CGFS86} (see~\cite[Lemma~2.1]{GT04}).

\begin{lemma}\label{lem:finner}
Let $V$ and $Z$ be finite sets, $D\ge1$, and let $S_1,\dots,S_r\subseteq V$ be such that every $v\in V$ lies in exactly $D$ of them. Let $f_j\ge0$ be a function on $Z^{S_j}$. Then
\[
\sum_{h\in Z^V}\prod_{j=1}^rf_j(h|_{S_j})^{1/D}\le\prod_{j=1}^r\Bigl(\sum_{g\in Z^{S_j}}f_j(g)\Bigr)^{1/D}.
\]
\end{lemma}

\begin{proof}
Sum over the values $h(v)$ for one $v\in V$ at a time. Exactly $D$ of the factors depend on $h(v)$, and H\"older's inequality with $D$ exponents equal to $D$ moves the sum inside these factors.
\end{proof}

\section{Counting down-sets by their boundary}\label{sec:B}

In this section we carry out Idea~2 of Section~\ref{sec:ideas}. We prove a more general statement than Theorem~\ref{thm:B}, in which a down-set is also weighted by the number of its maximal elements. For a down-set $F$ of $[m]^n$ let $\max F$ be the set of its maximal elements, which is the antichain that generates $F$, and let $P_i(F)=\#\{x:(x,i)\in\partial F\}$, so that
$|\partial F|=\sum_{i=1}^nP_i(F)$.

\begin{theorem}\label{cor:B}
For every $Y\ge1$ there are constants $c,C>0$ and numbers $0<\eta_k\le Ce^{-ck}$, $k\ge3$, such that the following holds. Let $n\ge k\ge3$, $m\ge1$ and $1/Y\le y\le Y$, and let $0\le W_i\le\frac1k$ be constants with $\sum_{i=1}^nW_i=1$. Then
\[
\sum_Fy^{|\max F|}\,(1+y)^{-(1+\eta_k)\sum_iW_iP_i(F)}\le2^{Ckm^{n-2}},
\]
where the sum is over all down-sets $F$ of $[m]^n$.
\end{theorem}

Theorem~\ref{thm:B} is the case $n=k$, $y=1$ and $W_i=\frac1k$. The number $1+y$ is the natural base: the subsets $A$ of a layer $L$ are antichains, and $\sum_{A\subseteq L}y^{|A|}=(1+y)^{|L|}$.

For Theorem~\ref{thm:main} only $y=1$ is needed, and the main idea is already visible for $n=k$. Then $\omega=1$, $T'$ consists of all directions of the base $[m]^{n-1}$, and $M(u)=b(u)$ below. The numbers $\gamma$ and $\omega-\gamma$ play the roles of $\frac14$ and $\frac34$ in Section~\ref{sec:ideas}, and $\gain(j)$ is what remains of the charge for a drop $j$ after paying for its $1+yj$ weighted choices.

We fix $Y$, and in the rest of this section $c$ and $C$ may depend on $Y$. Let $1/Y\le y\le Y$ and
\[
\omega=\log_2(1+y),\qquad\gamma=\tfrac12\log_2\frac{(1+y)^2}{1+2y},\qquad
\gain(j)=\gamma+(\omega-\gamma)j-\log_2(1+yj)\quad(j\ge0).
\]
Since $(1+y)^2>1+2y$, we have $0<\gamma<\omega$. The function $\gain$ is convex, and $\gain(0)=\gamma$, $\gain(1)=0$, $\gain(2)=\gamma$. Hence $\gain(j)\ge(j-1)\gamma$ for $j\ge2$. (For $y=1$ the numbers $\frac14$ and $\frac34$ of Idea~2 are replaced by $\gamma=\frac12\log_2\frac43\approx0.21$ and $1-\gamma$. Every number in $(0,2-\log_23)$ could be used here; what matters is that $\gain(j)>0$ for all $j\ne1$.) For $D\ge2$ let
\[
\zeta_D=\sum_{j\ge0,\,j\ne1}2^{-D\gain(j)},\qquad \beta_D=\tfrac1D\log_2(1+\zeta_D),\qquad \eta_k=\sup_{1/Y\le y\le Y}\frac{\beta_{k-1}}\omega .
\]
As $\gamma$ and $\omega$ are continuous and positive on $[1/Y,Y]$, we have $\gamma,\omega\ge c$, so $\zeta_D\le C2^{-cD}$ and $\eta_k\le Ce^{-ck}$. The number $\beta_D$ is a small extra charge that makes the sum over each group below at most $1$.

\subsection{Height functions}
Every weight vector allowed in Theorem~\ref{cor:B} is a convex combination of vectors $\frac1k\ind_T$ with $|T|=k$, so by H\"older's inequality it is enough to treat these; see the end of this section. For a given $T$ we use a second average, over the coordinate $i_0\in T$ in whose direction the height is measured.

Let $T$ be a set of $k$ coordinates, let $i_0\in T$, and put $D=k-1\ge2$. We shall count with weight $\frac1k$ on the coordinates in $T$, and the height is measured in direction $i_0$. By symmetry we may assume that $i_0=n$. Let $T'=T\setminus\{n\}$, so $|T'|=D$. A down-set $F$ of $[m]^n$ is determined by its height function
\[
h:[m]^{n-1}\to\{0,\dots,m\},\qquad h(w)=\#\{j:(w,j)\in F\},
\]
which is nonincreasing in each coordinate, and
\begin{equation}\label{eq:Ph}
P_n(F)=\#\{w:0<h(w)<m\},\qquad P_i(F)=\sum_{w:\,w+e_i\in[m]^{n-1}}\bigl(h(w)-h(w+e_i)\bigr)\quad(i<n).
\end{equation}
For any function $h:[m]^{n-1}\to\{0,\dots,m\}$ let $b(w)=\max_{i<n}h(w+e_i)$, where $h$ is taken to be $0$ outside $[m]^{n-1}$. The maximal elements of $F$ are the elements $(w,h(w)-1)$ with $h(w)>b(w)$, so
\begin{equation}\label{eq:maxF}
|\max F|=\#\{w:h(w)>b(w)\}.
\end{equation}

Let $V$ be the set of all $u\in[m]^{n-1}$ with $u_i\le m-2$ for $i\in T'$. (It is empty if $m=1$, and then empty products are $1$.) For $u\in V$ let $U(u)=\{u+e_i:i\in T'\}\subseteq[m]^{n-1}$ and $M(u)=\max_{U(u)}h$. We always have $M(u)\le b(u)$, with equality if $n=k$.

The plan is as follows. We define a factor $\Phi_u(h)$ for each $u\in V$, which depends on $h$ on two consecutive layers only: on the set $U(u)$, and through the numbers $b(w)$, $w\in U(u)$, on the layer above it. For given values on the higher layer, the sum of $\Phi_u$ over the values on $U(u)$ is at most $1$ (Lemma~\ref{lem:onelayer}). So we can sum out one layer after the other with Finner's inequality (Lemma~\ref{lem:sumout}). On the other hand, for the height function of a down-set $F$ the product of the $\Phi_u^{1/D}$ is, up to boundary terms, at least
$y^{|\max F|}2^{-\operatorname{cost}(F)}$ (Lemma~\ref{lem:lower}), where
\begin{equation}\label{eq:cost}
\operatorname{cost}(F)=(\gamma+\beta_D)P_n(F)+\frac{\omega-\gamma}D\sum_{i\in T'}P_i(F).
\end{equation}

\subsection{One group}
Let $w\in U(u)$ have the drop $j=M(u)-b(w)$. For given $b(w)$ and $M(u)$ the possible values of $h(w)$ are $b(w),\dots,M(u)$, and all but the first give a maximal element. With a factor $y$ for each maximal element they contribute $1+yj$. So $w$ should be charged
\[
\gamma+(\omega-\gamma)j+\beta_D=\log_2(1+yj)+\gain(j)+\beta_D ,
\]
and away from the walls and from the heights $0$ and $m$ the factor is
\[
\Phi_u(h)=\ind[h\ge b\text{ on }U(u)]\prod_{w\in U(u)}y^{\ind[h(w)>b(w)]}\,2^{-(\gamma+\beta_D)-(\omega-\gamma)(M(u)-b(w))}.
\]
Two cases need a change. If $b(w)=m$, then $h(w)=m$ is forced, and we charge nothing. If $M(u)=0$, then $h=0$ on $U(u)$, and again we charge nothing. So we call the pair $(u,w)$ \emph{active} if $b(w)<m$ and $M(u)>0$. If $(u,w)$ is not active and $h\ge b$ on $U(u)$, then $M(u)=b(w)=h(w)$, so there is no charge for a drop and no factor $y$ either.

The second case has a side effect. If $h$ vanishes on the layer above $U(u)$, then both $M(u)=0$, which is not charged, and $M(u)>0$ are possible, and together they could contribute more than $1$. To avoid this we fix the support $S=\{h>0\}$ in advance; there are at most $2^{2m^{n-2}}$ choices, which is a boundary term. For a down-set $S$ of $[m]^{n-1}$ let $\Phi_u(h)=0$ unless $h\ge b$ and $\{h>0\}=S$ on $U(u)$, and in this case let
\[
\Phi_u(h)=\prod_{w\in U(u)}y^{\ind[h(w)>b(w)]}\,2^{-(\gamma+\beta_D)\ind[(u,w)\text{ active}]-(\omega-\gamma)(M(u)-b(w))} .
\]

\begin{lemma}\label{lem:onelayer}
Fix $S$, $u\in V$ and the values of $h$ on the layer of rank $\rk(u)+2$. Then the sum of $\Phi_u(h)$ over all $h|_{U(u)}\in\{0,\dots,m\}^{U(u)}$ is at most $1$.
\end{lemma}

\begin{proof}
The numbers $b(w)$, $w\in U(u)$, are fixed. We first sum over the $h|_{U(u)}\ge b$ with a given maximum $M$. With $j_w=M-b(w)$, each $w$ has the values $b(w),\dots,M$ or fewer, so for an active pair the sum of $y^{\ind[h(w)>b(w)]}$ is at most $1+yj_w$. Together with the charge of the pair this gives at most
\[
a_w=(1+yj_w)\,2^{-(\gamma+\beta_D)-(\omega-\gamma)j_w}=2^{-\gain(j_w)-\beta_D}\le1 .
\]

\emph{Case 1: some $b(w_0)=m$.} Then $M=m$. Each $w$ with $b(w)=m$ has $h(w)=m$ and contributes $1$, and every other $w$ is active and contributes at most $a_w\le1$. The sum is at most $1$.

\emph{Case 2: all $b(w)<m$.} If $M>0$, then all pairs are active. So $M$ contributes at most $\prod_wa_w\le\frac1D\sum_wa_w^D$, by the inequality between the arithmetic and geometric means. For fixed $w$, different $M$ give different integers $j_w\ge0$. So the values $M>0$ together contribute at most
$\sum_{j\ge0}2^{-D\gain(j)-D\beta_D}=(1+\zeta_D)2^{-D\beta_D}=1$, where the $1$ is the term $j=1$. The value $M=0$ is possible only if $S\cap U(u)=\emptyset$; then it is the only possible value, and it contributes at most $1$.
\end{proof}

\subsection{All layers}
A site $w\in[m]^{n-1}$ lies in $U(u)$ exactly for those $u=w-e_i$, $i\in T'$, that belong to $V$. Let $D-r_w$ be their number. If $r_w>0$, then $w$ lies on one of the $2D$ \emph{walls} $w_i=0$ and $w_i=m-1$, $i\in T'$. For such $w$ we use the additional factor
\[
\psi_w(h)=\ind[h(w)\ge b(w)]\,y^{\ind[h(w)>b(w)]}\,2^{-(h(w)-b(w))},
\]
whose sum over $h(w)$ is at most $1+y$. (A bound by the number of values of $h(w)$ would cost a factor $\log_2(m+1)$ in the exponent of Theorem~\ref{cor:B}. The geometric weight avoids this, because by~\eqref{eq:wall} its cost telescopes along the walls.) Put
\[
\Psi_S(h)=\prod_{u\in V}\Phi_u(h)^{1/D}\prod_{w:\,r_w>0}\psi_w(h)^{r_w/D}.
\]

\begin{lemma}\label{lem:sumout}
For every down-set $S$ of $[m]^{n-1}$ the sum of $\Psi_S(h)$ over all functions $h:[m]^{n-1}\to\{0,\dots,m\}$ is at most $(1+y)^{2Dm^{n-2}}$.
\end{lemma}

\begin{proof}
We sum over the values of $h$ on the layers of $[m]^{n-1}$, starting with the layer of rank $0$ and going up. When we reach rank $s$, the factors $\Phi_u$ with $\rk(u)\le s-2$ and $\psi_w$ with $\rk(w)\le s-1$ have already been bounded by constants, and the remaining ones that involve this layer are the $\Phi_u$ with $\rk(u)=s-1$ and the $\psi_w$ with $\rk(w)=s$. The sets $U(u)$ with $u\in V$ and $\rk(u)=s-1$, together with the
sets $\{w\}$ with $\rk(w)=s$, each taken $r_w$ times, cover every site of the layer exactly $D$ times. So Lemma~\ref{lem:finner} and
Lemma~\ref{lem:onelayer} bound the sum over the layer, for any values of $h$ on the higher layers, by $\prod_{\rk(w)=s}(1+y)^{r_w/D}$. As $r_w\le D$ and there are at most $2Dm^{n-2}$ sites on the walls, the product over $s$ is at most $(1+y)^{2Dm^{n-2}}$.
\end{proof}

\begin{lemma}\label{lem:lower}
Let $h$ be the height function of a down-set $F$ of $[m]^n$, and let $S=\{h>0\}$. Then $\Psi_S(h)\ge y^{|\max F|}\,2^{-\operatorname{cost}(F)-CDm^{n-2}}$.
\end{lemma}

\begin{proof}
Since $h$ is nonincreasing, $h\ge b$, so no factor vanishes. A site $w$ with $h(w)>b(w)$ receives a factor $y^{1/D}$ from each of the $D-r_w$ sets $U(u)$ that contain it, and $y^{r_w/D}$ from $\psi_w$. By~\eqref{eq:maxF} the powers of $y$ multiply to $y^{|\max F|}$. The other factors are at most $1$, and we bound the \emph{cost} $-\log_2z$ of these factors $z$, kind by kind.

\emph{Drops.} We claim that for each $i\in T'$
\begin{equation}\label{eq:tele}
\sum_{u\in V}\bigl(M(u)-b(u+e_i)\bigr)\le\sum_{u\in V}\bigl(b(u)-b(u+e_i)\bigr)\le P_i(F)+m^{n-2}.
\end{equation}
The first inequality holds because $M(u)\le b(u)$. On a line in direction $i$ the second sum telescopes to $b(x)-b(z)$, where $x_i=0$ and $z_i=m-1$. As $b(x)\le h(x)$, we have
$b(x)-b(z)\le(h(x)-h(z))+(h(z)-b(z))$. By~\eqref{eq:Ph} the first terms add up to at most $P_i(F)$ over all these lines. The second terms are bounded by the following observation.
\begin{equation}\label{eq:wall}
\text{On each wall the sum of }h(w)-b(w)\text{ is at most }m^{n-2}.
\end{equation}
Indeed, let the wall be $w_i=0$ or $w_i=m-1$, and choose $l<n$ with $l\ne i$, which is possible because $n-1\ge2$. Then $h(w)-b(w)\le h(w)-h(w+e_l)$, with $h=0$ outside $[m]^{n-1}$. This telescopes along lines in direction $l$ to at most $m$ per line, and the wall contains $m^{n-3}$ such lines. This proves~\eqref{eq:wall} and~\eqref{eq:tele}. Every $w\in U(u)$ is
$u+e_i$ for exactly one $i$, so the drops cost at most $\frac{\omega-\gamma}D\sum_{i\in T'}(P_i(F)+m^{n-2})$ in total.

\emph{Active pairs.} Each active pair costs $\frac1D(\gamma+\beta_D)$, and every $w$ lies in at most $D$ sets $U(u)$. So the active pairs $(u,w)$ with $0<h(w)<m$ cost at most $(\gamma+\beta_D)P_n(F)$. The active pairs with $h(w)=0$ or $h(w)=m$ are boundary terms, and it is enough to count them.
If $h(w)=0$ and $w=u+e_i$, then $h(u)\ge M(u)>0=h(u+e_i)$. For given $i$, every line in direction $i$ contains at most one such $u$. So there are at most $Dm^{n-2}$ of these pairs. If $h(w)=m$ and
$b(w)<m$, then $w$ is a maximal element of the down-set $\{h=m\}$. These elements form an antichain, which has at most one element on each line in a given direction, so there are at most $m^{n-2}$ of them, and they lie in at most $Dm^{n-2}$ pairs. Hence the
active pairs cost at most $(\gamma+\beta_D)(P_n(F)+2m^{n-2})$ in total.

\emph{Walls.} The factors $\psi_w^{r_w/D}$ cost at most $h(w)-b(w)$ each, and only those with $w$ on a wall are present. By~\eqref{eq:wall} they cost at most $2Dm^{n-2}$ in total.

Since $\omega$, $\gamma$ and $\beta_D$ are at most $C$, the lemma follows by adding up.
\end{proof}

\subsection{Proof of Theorem~\ref{cor:B}}
By~\eqref{eq:trivial} there are at most $2^{2m^{n-2}}$ down-sets $S$ of $[m]^{n-1}$. So Lemmas~\ref{lem:lower} and~\ref{lem:sumout} give
\[
\sum_Fy^{|\max F|}\,2^{-\operatorname{cost}(F)}\le2^{CDm^{n-2}}\sum_S\sum_h\Psi_S(h)\le2^{Ckm^{n-2}},
\]
where $F$ runs over all down-sets of $[m]^n$. This holds for every $i_0\in T$, with
\[
\operatorname{cost}(F)=(\gamma+\beta_{k-1})P_{i_0}(F)+\frac{\omega-\gamma}{k-1}\sum_{i\in T\setminus\{i_0\}}P_i(F).
\]
The average of these costs over $i_0\in T$ is $\frac1k(\omega+\beta_{k-1})\sum_{i\in T}P_i(F)$, which is at most $(1+\eta_k)\frac\omega k\sum_{i\in T}P_i(F)$. By H\"older's inequality the sum of $y^{|\max F|}2^{-(\text{average cost})}$ is at most the geometric mean of the $k$ sums. This proves the theorem for $W=\ind_T/k$, the vector with entries $\frac1k$ in $T$ and $0$ elsewhere.

In general the vector $kW$ lies in the polytope $\{x\in[0,1]^n:\sum x_i=k\}$, whose vertices are the indicator vectors of $k$-element sets. So $W=\sum_T\lambda_T\ind_T/k$ is a convex combination over $k$-sets $T$, and the claim follows from H\"older's inequality with exponents $1/\lambda_T$. \qed

\section{A normalized matching flow with weights \texorpdfstring{$O(1/n)$}{O(1/n)}}\label{sec:flow}

In this section we prove Theorem~\ref{thm:flow}. We first recall Harper's product construction and define the flow, then prove a local estimate for the layer sizes with constants that do not depend on $t$, deduce that the two halves of a block receive almost equal shares, and finally average over the orders of the coordinates.

Throughout the section $t\ge2$ is fixed, $q=t-1$, and all constants are independent of $t$. Normalized matching flows on $[t]^m$ are defined as in Section~\ref{sec:ingredients}, by~\eqref{eq:out} and~\eqref{eq:in} with $m$ in place of $n$.
For $m=1$ the only such flow is $W_1(x)=1$ for $x<q$. Averages of normalized matching flows are normalized matching flows.

\subsection{Harper's product flow}
Let a set of $M=m_1+m_2$ coordinates be the disjoint union of blocks $A$ and $B$ with $m_1$ and $m_2$ elements. For $0\le s\le Mq$ let
\[
p_s(a)=\frac{N_{m_1}(a)N_{m_2}(s-a)}{N_M(s)}
\]
be the distribution of $\rk(x_A)$ when $x\in[t]^M$ is uniform of rank $s$, and let $G_s$ be its distribution function.

\begin{lemma}\label{lem:couple}
$G_s(a-1)\le G_{s+1}(a)\le G_s(a)$ for $0\le s<Mq$ and all integers $a$.
\end{lemma}

\begin{proof}
The ratio $p_{s+1}(a)/p_s(a)$ is a constant times $N_{m_2}(s+1-a)/N_{m_2}(s-a)$, which is nondecreasing in $a$ since $N_{m_2}$ is log-concave (it may be $0$ or $\infty$ near the ends). So $p_{s+1}$ stochastically
dominates $p_s$, which is the second inequality. The first is the same statement for $\rk(x_B)$: $1-G_{s+1}(a)$ and $1-G_s(a-1)$ are the probabilities that $\rk(x_B)\le s-a$ in
rank $s+1$ and in rank $s$.
\end{proof}

This monotonicity is a case of a theorem of Efron~\cite[Sections~2 and~3]{Efr65}; see also~\cite[Theorem~6.1 and Remark~6.2]{SW14}. By the lemma there is a number $\sigma(a,b)\in[0,1]$, the \emph{share} of $A$, such that for $s=a+b$
\begin{equation}\label{eq:share}
\sigma(a,b)p_s(a)=G_s(a)-G_{s+1}(a),\qquad(1-\sigma(a,b))p_s(a)=G_{s+1}(a)-G_s(a-1).
\end{equation}
It is unique if $p_s(a)>0$, and if $p_s(a)=0$ both right-hand sides vanish. The number $1-\sigma$ is the share of $B$, defined in the same way with the blocks exchanged. Terms in which an argument is $-1$ are $0$, since $N_m(-1)=0$. If $a=m_1q$, then $\sigma(a,b)=0$, since
$G_s(a)=G_{s+1}(a)=1$. In the same way $1-\sigma(a,b)=0$ if $b=m_2q$. Adding the two formulas in~\eqref{eq:share}, taken at $a-1$ and at $a$, we get for all $a$
\begin{equation}\label{eq:shareid}
\sigma(a-1,s-a+1)p_s(a-1)+(1-\sigma(a,s-a))p_s(a)=p_{s+1}(a).
\end{equation}

\begin{lemma}\label{lem:product}
Let $W^A$ and $W^B$ be normalized matching flows for the blocks $A$ and $B$. For $x\in[t]^{A\cup B}$ different from the top element let
\[
W_i(x)=\begin{cases}\sigma(\rk(x_A),\rk(x_B))\,W^A_i(x_A)&i\in A,\\(1-\sigma(\rk(x_A),\rk(x_B)))\,W^B_i(x_B)&i\in B.\end{cases}
\]
Then $W$ is a normalized matching flow.
\end{lemma}

\begin{proof}
Condition~\eqref{eq:out} holds because the share of a block vanishes when the block is at its top element. For~\eqref{eq:in} let $\rk(y)=s+1$, $a=\rk(y_A)$ and $b=\rk(y_B)$. The left-hand side of~\eqref{eq:in} is
\begin{multline*}
\sigma(a-1,b)\frac{N_{m_1}(a-1)}{N_{m_1}(a)}+(1-\sigma(a,b-1))\frac{N_{m_2}(b-1)}{N_{m_2}(b)}\\
=\frac{N_M(s)}{N_{m_1}(a)N_{m_2}(b)}\bigl[\sigma(a-1,b)p_s(a-1)+(1-\sigma(a,b-1))p_s(a)\bigr],
\end{multline*}
which by~\eqref{eq:shareid} equals $N_M(s)p_{s+1}(a)/(N_{m_1}(a)N_{m_2}(b))=N_M(s)/N_M(s+1)$.
\end{proof}

This is Harper's construction~\cite[Product Theorem, p.~49]{Har74}, which applies to products of any two posets with a normalized matching flow and log-concave layer sizes; see~\cite[Section~4.1]{FRT26} and~\cite[Theorem~9]{Wil24}. We have included the proof for completeness; Williams~\cite{Wil24} points out an error in Harper's proof of the inequality between consecutive layers of the product and corrects it. In~\cite[Section~4]{FRT26} the construction is used with $m_2=1$.

\subsection{The halving flow}\label{sec:halving}
Fix the binary tree on the positions $1,\dots,n$ in which a block of $m\ge2$ positions splits into its first $\lceil m/2\rceil$ and last $\lfloor m/2\rfloor$ positions. For a permutation $\pi$ of
$\{1,\dots,n\}$ put coordinate $i$ at position $\pi(i)$ and apply Lemma~\ref{lem:product} along the tree, starting from the leaves. The result, with the coordinates put back in their places, is a normalized matching flow on $[t]^n$, which we call $W^\pi$. The \emph{halving flow} $W$ is the average of $W^\pi$ over all $\pi$. We shall
prove that $W$ satisfies Theorem~\ref{thm:flow}.

\subsection{A local estimate}
The method of this subsection, exponential tilting combined with a local limit estimate, is classical. It was used for the layer sizes of $[t]^n$ in~\cite[Section~3]{FRT26} and, with constants uniform in $t$, in~\cite[Section~4.3]{Ash}. We need the ratio of consecutive layer sizes with an error $O(1/(mq))$ in the whole range $u\in[\theta_0,1-\theta_0]$ defined next.

Fix $\theta_0\in(0,\frac12)$; constants in the rest of this subsection and in the next one may depend on $\theta_0$. For $u\in(0,1)$ let $\tau(u)\in\mathbb R$ be such that the distribution $\mu_u$ on $\{0,\dots,q\}$ with weights
proportional to $e^{\tau(u)j}$ has mean $uq$. Let $V(u)$ be its variance and $\varphi_u(\xi)=\sum_j\mu_u(j)e^{i\xi(j-uq)}$.

\begin{lemma}\label{lem:tilt}
For $u\in[\theta_0,1-\theta_0]$ and $|\xi|\le\pi$ we have $cq^2\le V(u)\le q^2$ and
\begin{gather}
|\tau(u)|\le\frac Cq,\qquad\frac cq\le\tau'(u)\le\frac Cq,\qquad|\tau''(u)|\le\frac Cq,\label{eq:theta}\\
|\varphi_u(\xi)|\le\exp\bigl(-c\min(q^2\xi^2,1)\bigr),\qquad|\varphi_u(\xi)|\le\frac C{q|\xi|}\quad(\xi\ne0).\label{eq:phi}
\end{gather}
\end{lemma}

\begin{proof}
By symmetry let $\tau=\tau(u)\le0$. If $\tau<0$, then $\mu_u$ is a geometric distribution conditioned to be at most $q$, so its mean $uq\ge\theta_0q$ is at most the mean $1/(e^{|\tau|}-1)$ of the geometric distribution. Hence
$|\tau|\le\log(1+\frac1{\theta_0q})\le\frac1{\theta_0q}$. So all weights $\mu_u(j)$ lie between $c/t$ and $C/t$. Writing the variance as $\frac12\sum\mu_u(i)\mu_u(j)(i-j)^2$ and comparing with the uniform distribution, whose variance is
$(t^2-1)/12\ge q^2/12$, we get $V(u)\ge cq^2$. Since $u'(\tau)=V/q$, we have $\tau'=q/V$ and $\tau''=-q^2\mu_3/V^3$, where $\mu_3$ is the third central moment and $|\mu_3|\le q^3$.

Next, $1-|\varphi_u(\xi)|^2=\sum\mu_u(i)\mu_u(j)(1-\cos\xi(i-j))\ge c(1-|\varphi_*(\xi)|^2)$, where $\varphi_*$ belongs to the uniform distribution, and
$|\varphi_*(\xi)|=|\sin(t\xi/2)|/(t|\sin(\xi/2)|)$. For $|\xi|\le\pi/q$ the inequality $|\sin z|\ge2|z|/\pi$ on $|z|\le\pi/2$ gives $1-|\varphi_*(\xi)|^2\ge\xi^2(t^2-1)/(3\pi^2)\ge q^2\xi^2/(3\pi^2)$. In particular
$|\varphi_*|^2\le\frac23$ at $|\xi|=\pi/q$, because $t^2-1\ge q^2$. On $(0,2\pi/t)$ the function $|\varphi_*|$ is decreasing, so this bound persists for $\pi/q\le|\xi|\le2\pi/t$. For $2\pi/t\le|\xi|\le\pi$ we have $|\varphi_*(\xi)|\le\pi/(t|\xi|)\le\frac12$. This proves the
first bound in~\eqref{eq:phi}. For the second, sum the geometric series: $|\varphi_u(\xi)|=\mu_u(0)|1-z^t|/|1-z|$ with $z=e^{\tau+i\xi}$, where $\mu_u(0)\le C/t$, $|1-z^t|\le C$ and $|1-z|\ge c|\xi|$.
\end{proof}

\begin{lemma}\label{lem:local}
There is $m_0=m_0(\theta_0)$ such that for $m\ge m_0$ and every integer $j$ with $u=\frac j{mq}\in[\theta_0,1-\theta_0]$
\[
\Bigl|\log\frac{N_m(j+1)}{N_m(j)}+\tau(u)\Bigr|\le\frac C{mq}.
\]
\end{lemma}

\begin{proof}
Let $\psi$ be the distribution of the sum of $m$ independent variables with distribution $\mu_u$. Its mean is $j$, and $N_m(j+1)/N_m(j)=e^{-\tau(u)}\psi(j+1)/\psi(j)$. With $\varphi=\varphi_u$ and $V=V(u)$,
\[
\psi(j+1)-\psi(j)=\frac1{2\pi}\int_{-\pi}^\pi\varphi(\xi)^m(e^{-i\xi}-1)\,d\xi .
\]
For $|\xi|\le c_1/q$ with $c_1$ small, $|\varphi(\xi)^m-e^{-mV\xi^2/2}|\le Cmq^3|\xi|^3e^{-cmq^2\xi^2}$, because the third moment is at most $q^3$. Also $e^{-i\xi}-1=-i\xi+O(\xi^2)$, and the odd term integrates to $0$ against
the Gaussian. So the part $|\xi|\le c_1/q$ of the integral is at most
\[
C\int(mq^3\xi^4+\xi^2)e^{-cmq^2\xi^2}d\xi\le\frac C{q^2m^{3/2}} .
\]
By~\eqref{eq:phi} the remaining part is at most $C\int_{c_1/q}^\pi\xi e^{-c(m-3)}(q\xi)^{-3}d\xi\le Ce^{-cm}/q^2$. Hence $|\psi(j+1)-\psi(j)|\le Cq^{-2}m^{-3/2}$. The same computation without the factor $e^{-i\xi}-1$, with
$(q\xi)^{-2}$ in the second part, has a main term of order $1/(q\sqrt m)$ from the Gaussian and an error $O(1/(qm))$, and gives $\psi(j)\ge c/(q\sqrt m)$ if $m_0$ is large. Therefore $\psi(j+1)/\psi(j)=1+O(1/(mq))$. We enlarge $m_0$ so that this ratio is at least $\frac12$, and take logarithms.
\end{proof}

\subsection{The shares are close to one half}

\begin{lemma}\label{lem:half}
There is $m_*=m_*(\theta_0)$ such that the following holds. Let $m_1,m_2\ge m_*$ with $|m_1-m_2|\le1$, and let the integers $a$, $b$ be such that $u=\frac a{m_1q}$ and $v=\frac b{m_2q}$ both lie in $[\theta_0,1-\theta_0]$. Then
\[
\bigl|\sigma(a,b)-\tfrac12\bigr|\le C\bigl(|u-v|+m_1^{-1/2}\bigr).
\]
\end{lemma}

\begin{proof}
The mean of $\sigma$ under $p_s$ is $m_1/M$, because by~\eqref{eq:share} it is the difference of the means of $p_{s+1}$ and $p_s$. So for blocks of almost equal size the bias $2\sigma-1$ has mean $O(1/m_1)$, and we show that it is small when $u$ is close to $v$. We follow $(2\sigma-1)p_s$ along the line $a+b=s$. Its increments are small multiples of $p_s$, because the first-order terms cancel for blocks of almost equal size, and $(2\sigma-1)p_s$ itself is
negligible far out in the tail. Summing the increments bounds the bias at $a$.

We take $m_*$ so large that Lemma~\ref{lem:local} applies with $\theta_0/2$ in place of $\theta_0$ to blocks of $m_1$, $m_2$ and $M=m_1+m_2$ coordinates. Exchanging the blocks replaces $\sigma$ by $1-\sigma$, so we may assume $u\le v$. Write $m=m_1$, $s=a+b$ and
$\bar u=\frac s{Mq}\in[u,v]$, and let $\Delta=\bar u-u\le v-u$. If $\Delta>\theta_0/8$ there is nothing to prove, so let $\Delta\le \theta_0/8$.

\emph{Setup.} For integers $a'\le a$ let $b'=s-a'$, $u'=\frac{a'}{m_1q}$, $v'=\frac{b'}{m_2q}$ and $\Delta'=\bar u-u'=\Delta+\frac{a-a'}{mq}$. Then $v'-\bar u=\frac{m_1}{m_2}\Delta'$. Let $a_*$ be the least $a'$ with
$\Delta'\le \theta_0/4$. For $a_*\le a'\le a$ both $u'$ and $v'$ lie in $[\frac{\theta_0}2,1-\frac{\theta_0}2]$. Put
\[
r_A(j)=\frac{N_{m_1}(j+1)}{N_{m_1}(j)},\qquad r_B(j)=\frac{N_{m_2}(j+1)}{N_{m_2}(j)},\qquad r_M=\frac{N_M(s+1)}{N_M(s)} .
\]

\emph{A recursion.} Write $p=p_s$ and let $y(a')=(2\sigma(a',b')-1)p(a')=2(G_s(a')-G_{s+1}(a'))-p(a')$. Since $p_{s+1}(a')=p(a')r_B(b')/r_M$ and $p(a'-1)=p(a')r_B(b')/r_A(a'-1)$, we have
\[
y(a')-y(a'-1)=p(a')-2p_{s+1}(a')+p(a'-1)=p(a')\,g(a'),\qquad g(a')=1-2e^{\eps_B}+e^{\eps_B-\eps_A},
\]
where $r_A(a'-1)=r_Me^{\eps_A}$ and $r_B(b')=r_Me^{\eps_B}$. Let $a_*<a'\le a$. By Lemma~\ref{lem:local} and~\eqref{eq:theta},
\[
\eps_A=\tau(\bar u)-\tau(u')+O\Bigl(\frac1{mq}\Bigr),\qquad \eps_B=\tau(\bar u)-\tau(v')+O\Bigl(\frac1{mq}\Bigr).
\]
Because $u'=\bar u-\Delta'$ and $v'=\bar u+\Delta'+O(\Delta'/m)$, Taylor's formula and~\eqref{eq:theta} give
\[
\eps_A=\tau'(\bar u)\Delta'+O\Bigl(\frac{\Delta'^2}q+\frac1{mq}\Bigr),\qquad \eps_B=-\tau'(\bar u)\Delta'+O\Bigl(\frac{\Delta'^2}q+\frac1{mq}\Bigr),
\]
so the terms of first order cancel in $\eps_A+\eps_B$. This is where we use $|m_1-m_2|\le1$. We get
\begin{equation}\label{eq:g}
|g(a')|\le|\eps_A+\eps_B|+C(\eps_A^2+\eps_B^2)\le\frac Cq\Bigl(\Delta'^2+\frac1m\Bigr).
\end{equation}

\emph{Decay of $p$.} We have $p(a'-1)/p(a')=e^{\eps_B-\eps_A}\le\exp(-c\Delta'/q+C/(mq))$, since $v'-u'\ge\Delta'$. The sum of $\Delta'$ over the first $j$ values $a'=a,a-1,\dots$ is $j\Delta+\frac{j(j-1)}{2mq}$. So we find for $0\le j\le a-a_*$
\begin{equation}\label{eq:decay}
\frac{p(a-j)}{p(a)}\le C\exp\Bigl(-\frac{c\Delta j}q-\frac{cj^2}{mq^2}\Bigr);
\end{equation}
the terms $Cj/(mq)$ in the exponent have been absorbed, as $Cj/(mq)\le C'+\frac c2j^2/(mq^2)$. Since $a-a_*\ge\frac{\theta_0}8mq-1$, this gives $p(a_*)\le Ce^{-cm}p(a)$.

\emph{Conclusion.} We sum the recursion from $a_*$ to $a$. As $|y(a_*)|\le p(a_*)$, \eqref{eq:g} and~\eqref{eq:decay} give
\[
|2\sigma(a,b)-1|=\frac{|y(a)|}{p(a)}\le Ce^{-cm}+\sum_{j\ge0}\frac Cq\Bigl(\Delta^2+\frac{j^2}{m^2q^2}+\frac1m\Bigr)\exp\Bigl(-\frac{c\Delta j}q-\frac{cj^2}{mq^2}\Bigr).
\]
Here $\frac1q\sum_j\exp(\cdots)\le C\min(\sqrt m,1/\Delta)$, and $\frac1q\sum_j\frac{j^2}{m^2q^2}\exp(-cj^2/(mq^2))\le C/\sqrt m$. So the right-hand side is at most
$C(\Delta^2+\frac1m)\min(\sqrt m,\frac1\Delta)+\frac C{\sqrt m}\le C(\Delta+\frac1{\sqrt m})$.
\end{proof}

\subsection{Proof of Theorem~\ref{thm:flow}}
\begin{proof}[\unskip\nopunct]
Let $W$ be the halving flow. Fix a coordinate $i$ and $x$ with $\frac14\le\bar x\le\frac34$, where $\bar x=\rk(x)/(qn)$. We may assume that $x_i<q$, and that $n$ is large, since $W_i(x)\le1$. We show
that the average of $W^\pi_i(x)$ over all $\pi$ with $\pi(i)$ prescribed is at most $C/n$.

Let $B_0\supset B_1\supset\cdots$ be the blocks of the tree that contain coordinate $i$, with $B_0$ the set of all coordinates, and let $B_j'=B_{j-1}\setminus B_j$. The size $n_j$ of $B_j$ is
$\lfloor n/2^j\rfloor$ or $\lceil n/2^j\rceil$ and depends only on $\pi(i)$, and $|n_j-|B_j'||\le1$. We have
\[
W_i^\pi(x)=\prod_{j\ge1}\sigma_j,
\]
where $\sigma_j$ is the share of $B_j$ against $B'_j$ at the element $x_{B_{j-1}}$, which is not the top element since $x_i<q$. Let $u_j$ and $v_j$ be the averages of $x_l/q$ over $l\in B_j$ and over $l\in B_j'$. For random $\pi$ with $\pi(i)$ prescribed,
$B_j\setminus\{i\}$ and $B_j'$ are uniformly random subsets of the other coordinates. By Hoeffding's inequality for sampling without replacement (\cite[Theorem~1 and Section~5]{Hoe63}; see also~\cite[Proposition~1.2]{BM15}),
\begin{equation}\label{eq:hoeff}
\PP\Bigl(|u_j-\bar x|\ge\lambda+\frac C{n_j}\Bigr)\le2e^{-cn_j\lambda^2},
\end{equation}
and the same holds for $v_j$.

Let $m_*$ be the constant of Lemma~\ref{lem:half} for $\theta_0=\frac18$, increased if necessary, and let $j_*$ be the last $j$ with $n_j,|B_j'|\ge m_*$. Since $n$ is large, $j_*\ge1$; the condition holds for all $1\le j\le j_*$, since $\min(n_j,|B_j'|)$ is nonincreasing in $j$; and
$n_{j_*}\le C$, because one of the two halves of $B_{j_*}$ has fewer than $m_*$ elements. Let $j_0$ be the least $j\le j_*$ such that $u_j$ or $v_j$ is outside $[\frac18,\frac78]$, and $j_0=\infty$ if there is none. By~\eqref{eq:hoeff}, $\PP(j_0=j)\le Ce^{-cn_j}$. For $j<j_0$, $j\le j_*$,
Lemma~\ref{lem:half} gives
\[
\sigma_j\le\tfrac12+CX_j\le\tfrac12e^{2CX_j},\qquad X_j=|u_j-v_j|+n_j^{-1/2}.
\]
For all other $j$ we use $\sigma_j\le1$. With $X=\sum_{j\le j_*}X_j$ we obtain
\[
W_i^\pi(x)\le\sum_{j=1}^{j_*}\ind[j_0=j]\,2^{-(j-1)}e^{CX}+2^{-j_*}e^{CX}.
\]
By~\eqref{eq:hoeff} the sub-Gaussian norm of $X_j$ (the least $z>0$ with $\EE e^{X_j^2/z^2}\le2$) is at most $Cn_j^{-1/2}$. The $n_j$ decrease geometrically down to $n_{j_*}\ge1$, so by the triangle inequality the sub-Gaussian norm of $X$ is at most
$C\sum_{j\le j_*}n_j^{-1/2}\le C$. No independence is needed here. As $2CX\le X^2/z^2+C^2z^2$ for every $z>0$, it follows that $\EE e^{2CX}\le C$. By the Cauchy--Schwarz inequality and $2^{-j}\le2n_j/n$,
\[
\EE W^\pi_i(x)\le C\sum_{j=1}^{j_*}2^{-j}\,\PP(j_0=j)^{1/2}+C2^{-j_*}\le\frac Cn\sum_{j=1}^{j_*}n_je^{-cn_j}+\frac{Cn_{j_*}}n\le\frac Cn .\qedhere
\]
\end{proof}

\begin{remark}\label{rem:four}
The constant in Theorem~\ref{thm:flow} is at least $4$. If $4\mid n$ and $x$ has $3n/4$ coordinates equal to $t-1$ and $n/4$ equal to $0$, then $\rk(x)=\frac34(t-1)n$ and only $n/4$ edges leave $x$. So $C_1\ge4$ for the constant $C_1$ of the theorem. We do not claim that $4$ is enough.
\end{remark}

\begin{remark}\label{rem:FRTflow}
The logarithm in the weights of the flow of~\cite[Lemma~4.7]{FRT26}, which adds one coordinate at a time, does not seem to be an artefact of the estimate; whether these weights are $O(1/n)$ was left open in~\cite[Section~9.1]{Ash}. Let $t=500$ and let $x$ have $x_i=249$, half of the other coordinates equal to $0$ and half equal to $499$. By symmetry the average over all orders depends only on the sizes of the blocks and on the numbers of coordinates $0$ and $499$ in them. We computed it from the recursion of Lemma~\ref{lem:product}, without sampling:
\begin{center}\footnotesize
\begin{tabular}{@{}lccccc@{}}
\toprule
$n$ & 9 & 17 & 33 & 65 & 129\\
\midrule
$n\,W_i(x)$, one coordinate at a time & 4.27 & 5.33 & 6.40 & 7.46 & 8.50\\
$n\,W_i(x)$, halving & 3.01 & 3.08 & 3.12 & 3.15 & 3.16\\
\bottomrule
\end{tabular}
\end{center}
For large $t$ this suggests growth like $\log n$ in the first row; we have no proof. In our proof a logarithm in the weights would cost more than a logarithm: $k$ would be of order $n/\log n$, and $e^{-c_*n}$ in Theorem~\ref{thm:main} would become $e^{-cn/\log n}$. Moreover, \cite{FRT26} bounds the weights only for $|\rk(x)-(t-1)n/2|\le tn^{3/5}$, and with this range the proof would give only $e^{-cn^{1/5}}$.
\end{remark}

\section{Proofs of Theorems~\ref{thm:main} and~\ref{thm:exp}}\label{sec:assembly}
We combine Theorems~\ref{cor:B} and~\ref{thm:flow}. Lemma~\ref{lem:flux} computes the flux exactly, Proposition~\ref{prop:param} does the counting for a given number of cubes and size of translations, and Section~\ref{sec:choice} chooses these parameters. Theorem~\ref{thm:exp} then follows quickly.

\subsection{The flux of a down-set}
For $0\le j\le qn$ let
\[
d(j)=1-\frac{N_n(j-1)}{N_n(j)} .
\]
Since $N_n$ is log-concave, $d$ is nonincreasing, and since $N_n$ is symmetric and unimodal, $d(j)\ge0$ for $j\le qn/2$ and $d(j)\le0$ for $j>qn/2$. For a down-set $F$ of $[t]^n$ define its \emph{deficit}
\[
\defi(F)=\sum_{v\in F\triangle H}|d(\rk(v))|\ge0 .
\]

\begin{lemma}\label{lem:flux}
Let $W$ be a normalized matching flow on $[t]^n$. Then for every down-set $F$ of $[t]^n$
\[
\sum_{(x,i)\in\partial F}W_i(x)\le\ell(t,n)-\defi(F),
\]
with equality if $F\ne[t]^n$.
\end{lemma}

\begin{proof}
An edge that enters an element of $F$ starts in $F$. So the left-hand side is the sum over $v\in F$ of the total weight of the edges leaving $v$ minus that of the edges entering $v$. By~\eqref{eq:out}
and~\eqref{eq:in} this difference is $d(\rk(v))$, or $d(\rk(v))-1$ if $v$ is the top element. Finally
\[
\sum_{v\in F}d(\rk(v))=\sum_{v\in H}d(\rk(v))-\sum_{v\in H\setminus F}d(\rk(v))+\sum_{v\in F\setminus H}d(\rk(v))=\sum_{v\in H}d(\rk(v))-\defi(F),
\]
and $\sum_{v\in H}d(\rk(v))=\sum_{j\le qn/2}(N_n(j)-N_n(j-1))=\ell(t,n)$.
\end{proof}

\subsection{Cutting the grid into cubes}
We cut the grid into $K^n$ cubes and average the flow over translations of relative size about $\delta$. The idea of the averaging is as follows. For every point $x$ of a cube with lowest corner $x_Q$ and side $m$, the box $x+[R]^n$ contains the fixed box $x_Q+(m-1)\mathbf e+[r]^n$, where $\mathbf e=(1,\dots,1)$ and $R=r+m-1$. So the average of the flow over the fixed box, which does not depend on $x$, is at most $(R/r)^n$ times its average over $x+[R]^n$, and
$(R/r)^n$ is close to $1$ if $m$ is much smaller than $r/n$. Given $n$, $t$, $K$ and $\delta$, let
\begin{itemize}[leftmargin=1.6em]
\item $m=\lceil t/K\rceil$, the side of a cube;
\item $t_1=Km\ge t$, the side of a grid that is divided exactly into $K^n$ cubes;
\item $r=\lceil\delta t_1\rceil$, the side of the box over which the flow is averaged for one cube;
\item $R=r+m-1$, the number of translations in each direction;
\item $t_2=t_1+R-1$, the side of a grid that contains all translates.
\end{itemize}
We place $F$ at every position $z\in[R]^n$ in $[t_2]^n$ and extend it to a down-set $F_z$ there. The averaged deficit $\adefi(F)$ below is needed only for Theorem~\ref{thm:flat}, and the parameter $y$ only for Theorem~\ref{thm:size}; for Theorem~\ref{thm:main} the reader may take $\Lambda=0$ and $y=1$ in Proposition~\ref{prop:param}.
For a down-set $F$ of $[t]^n$ and $z\in[R]^n$ let
\begin{equation}\label{eq:Fz}
F_z=\bigl\{v\in[t_2]^n:(\max(v_i-z_i,0))_{i\le n}\in F\bigr\},\qquad
\adefi(F)=\frac1{R^n}\sum_{z\in[R]^n}\defi(F_z),
\end{equation}
where $F_z$ is a down-set of $[t_2]^n$ and its deficit is taken in $[t_2]^n$.

\begin{proposition}\label{prop:param}
For every $Y\ge1$ there are positive constants $c_Y,C,n_0$ such that the following holds. Let $n\ge n_0$, let $K$ be an integer with $16\le K\le t$ and let $0<\delta\le\frac1{16}$ be such that $n(\delta+K/t)\le3$ and $\delta K\ge n$. Put
\[
\mathcal E=e^{-c_Yn}+n\Bigl(\delta+\frac Kt\Bigr)+\frac n{\delta K}+\frac{n^{5/2}K}t .
\]
Then for every $\Lambda\ge0$ and $1/Y\le y\le Y$
\[
\sum_{F:\,\adefi(F)\ge\Lambda}y^{|\max F|}\le(1+y)^{(1+C\mathcal E)\ell(t,n)-\Lambda},
\]
where the sum is over down-sets $F$ of $[t]^n$. In particular, at most $2^{(1+C\mathcal E)\ell(t,n)-\Lambda}$ down-sets $F$ of $[t]^n$ satisfy $\adefi(F)\ge\Lambda$.
\end{proposition}

\begin{proof}
In this proof $c$ and $C$ may depend on $Y$, and $\eta_k$ is the number in Theorem~\ref{cor:B}. Let $C_1$ be the constant of Theorem~\ref{thm:flow}, $k=\lfloor n/C_1\rfloor$, and let $n_0\ge8$ be such that $k\ge3$ for $n\ge n_0$.
We have $t\le t_1<t+K$, and $m-1\le t/K$, so
\begin{equation}\label{eq:t2}
t_2-t\le K+2\delta t+\frac tK\qquad\text{and}\qquad\Bigl(\frac{t_2}t\Bigr)^n\le C,
\end{equation}
where we used $\frac nK\le\frac n{\delta K}\le1$. A down-set of $[t]^n$ is also a down-set of $[t_1]^n$, and from now on we regard $F$ as a down-set of $[t_1]^n$; this changes neither $F_z$ nor $\max F$.

\emph{The averaged flow.} Let $W$ be the flow of Theorem~\ref{thm:flow} on $[t_2]^n$, and for $x\in[t_1]^n$ let
\[
\overline W_i(x)=\frac1{R^n}\sum_{z\in[R]^n}W_i(x+z).
\]
All points $x+z$ lie in $[t_2]^n$. If $(x,i)\in\partial F$, then $(x+z,i)\in\partial F_z$. By Lemma~\ref{lem:flux}, applied to $F_z$ and averaged over $z$,
\begin{equation}\label{eq:flux2}
\sum_{(x,i)\in\partial F}\overline W_i(x)\le\ell(t_2,n)-\adefi(F).
\end{equation}

\emph{Cubes.} Divide $[t_1]^n$ into $K^n$ cubes of side $m$. Call a cube \emph{good} if it contains a point $x$ with $|\rk(x)-\frac12(t_1-1)n|\le\frac18(t_1-1)n$, and \emph{bad} otherwise. If $x$ is any point of a good cube and $z\in[R]^n$, then
\begin{equation}\label{eq:window}
\tfrac14(t_2-1)n\le\rk(x+z)\le\tfrac34(t_2-1)n .
\end{equation}
Indeed, ranks vary by at most $(m-1)n$ in a cube, $0\le\rk(z)\le(R-1)n$ and $t_2-1=(t_1-1)+(R-1)$, so both inequalities follow from $(m-1)+\frac14(R-1)\le\frac18(t_1-1)$. This holds because
$R-1=(m-1)+(r-1)$, where $m-1\le\frac1K(t_1-1)\le\frac1{16}(t_1-1)$ and $r-1\le\delta t_1\le\frac1{16}t_1\le\frac18(t_1-1)$.

Let $Q$ be a cube with lowest corner $x_Q$. If $Q$ is bad, let $W^Q=(\frac1n,\dots,\frac1n)$. If $Q$ is good, let
\[
W^Q_i=\frac1{r^n}\sum_{z\in(m-1)\mathbf e+[r]^n}W_i(x_Q+z).
\]
By~\eqref{eq:window} the points $x_Q+z$ lie in the range where $W_i\le C_1/n$, and none of them is the top element. So in both cases $\sum_iW_i^Q=1$ and $0\le W_i^Q\le C_1/n\le\frac1k$. If $x\in Q$, then
$x_Q+(m-1)\mathbf e+[r]^n\subseteq x+[R]^n$, because the coordinates of $x-x_Q$ lie between $0$ and $m-1$. As $W\ge0$, it follows that for a good cube $Q$
\begin{equation}\label{eq:slow}
W^Q_i\le\Bigl(\frac Rr\Bigr)^n\overline W_i(x)\le\Bigl(1+\frac{Cn}{\delta K}\Bigr)\overline W_i(x)\qquad(x\in Q),
\end{equation}
since $R/r\le1+m/r\le1+1/(\delta K)$ and $n\le\delta K$.

\emph{The cost of a down-set.} For a down-set $F$ of $[t_1]^n$ let
\[
\mathcal B(F)=\sum_Q\sum_{i=1}^nW_i^QP_i(F\cap Q),
\]
where $P_i(F\cap Q)$ is the number of pairs $(x,i)\in\partial F$ with $x,x+e_i\in Q$. By~\eqref{eq:slow} and~\eqref{eq:flux2}, and since $\adefi(F)\ge0$, the good cubes contribute at most $(1+\frac{Cn}{\delta K})\,\ell(t_2,n)-\adefi(F)$.
A line in direction $i$ contains at most one pair $(x,i)\in\partial F$, so the bad cubes contribute at most $\frac1n$ times the number of lines, in all $n$ directions, that meet a bad cube. If a line in direction $i$ contains a point $x$ of a bad cube, then
\[
\Bigl|\sum_{l\ne i}\Bigl(x_l-\frac{t_1-1}2\Bigr)\Bigr|\ge\frac{(t_1-1)n}8-\frac{t_1-1}2\ge\frac{(t_1-1)n}{16},
\]
since $n\ge8$. By Hoeffding's inequality at most $2e^{-n/128}t_1^{n-1}$ lines in direction $i$ have this property. Hence
\[
\mathcal B(F)\le\Bigl(1+\frac{Cn}{\delta K}\Bigr)\ell(t_2,n)-\adefi(F)+2e^{-n/128}t_1^{n-1}.
\]
We now fix $c_Y<\frac1{128}$ so small that also $\eta_k\le Ce^{-c_Yn}$. By Lemma~\ref{lem:sizes} and~\eqref{eq:t2}, $\ell(t_2,n)\le\bigl(1+Cn(\delta+\frac Kt+\frac1K)\bigr)\ell(t,n)$ and $t_1^{n-1}\le C\sqrt n\,\ell(t,n)$. Thus
\begin{equation}\label{eq:budget}
\mathcal B(F)\le(1+C\mathcal E)\,\ell(t,n)-\adefi(F).
\end{equation}

\emph{Counting.} Index the cubes by $\kappa\in[K]^n$ in the natural way. We say that $F$ \emph{meets} $Q_\kappa$ if $F\cap Q_\kappa\ne\emptyset$, and that $F$ \emph{crosses} $Q_\kappa$ if in addition $Q_\kappa\not\subseteq F$. The sets of $\kappa$ such that $F$ meets $Q_\kappa$, and such that
$F$ contains $Q_\kappa$, are down-sets of $[K]^n$. By~\eqref{eq:trivial} there are at most $2^{4K^{n-1}}$ possibilities for this pair of sets. If $F$ meets $Q_\kappa$, then $F$ contains the lowest corner of $Q_\kappa$, and hence all of $Q_{\kappa-\mathbf e}$ if
$\kappa-\mathbf e\in[K]^n$. So on every line $\{\kappa+s\mathbf e:s\in\mathbb Z\}$ at most one cube is crossed, and $F$ crosses at most $nK^{n-1}$ cubes. Cubes that are not crossed contribute $0$ to $\mathcal B(F)$. For a fixed pair of sets, $F$ is determined by
its intersections with the crossed cubes. 

\emph{Maximal elements.} We compare $|\max F|$ with the sum of $|\max(F\cap Q)|$ over the crossed cubes $Q$. An element of $\max F$ in a crossed cube $Q$ belongs to $\max(F\cap Q)$. If it lies in a cube that is not crossed, then this cube is contained in $F$ and the element is its top element; such cubes have pairwise incomparable indices $\kappa$, so there are at most $K^{n-1}$ of them. Conversely, an element of $\max(F\cap Q)$ that is not in $\max F$ lies on one of the $n$ upper faces of $Q$. Each face is a copy of $[m]^{n-1}$ and contains at most $m^{n-2}$ elements of an antichain. Therefore
\[
\Bigl||\max F|-\sum_{Q\text{ crossed}}|\max(F\cap Q)|\Bigr|\le K^{n-1}+nK^{n-1}\cdot nm^{n-2}.
\]

\emph{Summation.} By Theorem~\ref{cor:B}, applied in each crossed cube, and since $k\le n$,
\[
\sum_Fy^{|\max F|}(1+y)^{-(1+\eta_k)\mathcal B(F)}\le2^{4K^{n-1}}\,Y^{K^{n-1}+n^2K^{n-1}m^{n-2}}\,\bigl(2^{Ckm^{n-2}}\bigr)^{nK^{n-1}} ,
\]
where the sum is over all down-sets of $[t_1]^n$. The right-hand side is $2$ to a power of at most
\begin{equation}\label{eq:Jterm}
CK^{n-1}+Cn^2K^{n-1}m^{n-2}\le Cn^2Kt_1^{n-2}\le C\,\frac{n^{5/2}K}t\,\ell(t,n)\le C\mathcal E\,\ell(t,n),
\end{equation}
where we used $K^{n-1}m^{n-2}=Kt_1^{n-2}$ and Lemma~\ref{lem:sizes}(i).

\emph{Conclusion.} If $\adefi(F)\ge\Lambda$, then $(1+\eta_k)\mathcal B(F)\le(1+C\mathcal E)\ell(t,n)-\Lambda$ by~\eqref{eq:budget}, because $\eta_k\le Ce^{-c_Yn}$. So the sum of $y^{|\max F|}$ over these $F$ is at most $(1+y)^{(1+C\mathcal E)\ell(t,n)-\Lambda}\,2^{C\mathcal E\ell(t,n)}$. As $\log_2(1+y)\ge c$, this proves the first claim, and $y=1$ gives the second.
\end{proof}

\subsection{Choice of the parameters}\label{sec:choice}
Let
\[
\eps=n^{3/2}\,t^{-1/3},\qquad\delta=\frac\eps n,\qquad K=\Bigl\lceil\frac{n^2}{\eps^2}\Bigr\rceil .
\]

\begin{lemma}\label{lem:choice}
If $n\ge16$ and $\eps\le1$, then the conditions on $K$ and $\delta$ in Proposition~\ref{prop:param} hold, and $\mathcal E\le e^{-c_Yn}+C\eps$.
\end{lemma}

\begin{proof}
Clearly $\delta\le\frac1{16}$ and $K\ge n^2\ge16$. We have $n\delta=\eps$ and $\delta K\ge n/\eps\ge n$, so $n/(\delta K)\le\eps$. As $\eps^3=n^{9/2}/t$ and $K\le2n^2/\eps^2$,
\[
\frac{n^{5/2}K}t\le\frac{2n^{9/2}}{\eps^2t}=2\eps,
\]
and hence also $nK/t\le2\eps$. In particular $K\le t$ and $n(\delta+K/t)\le3$.
\end{proof}

\begin{proof}[Proof of Theorem~\ref{thm:main}]
We put $c_*=c_{e^2}$, the constant of Proposition~\ref{prop:param} for $Y=e^2$. For this theorem alone $Y=1$ would do, with a larger constant; the larger $Y$ is needed for Theorem~\ref{thm:size}. Let $n_2\ge16$ be at least as large as the constants $n_0$ of Proposition~\ref{prop:param} and $n_1$ of Proposition~\ref{prop:cont}. If $n\ge n_2$ and $\eps\le1$, the theorem is the case $\Lambda=0$ of Proposition~\ref{prop:param}, by Lemma~\ref{lem:choice}. If $n<n_2$ or $\eps>1$, then $E(n,t)\ge c$, and it suffices to show that $\log_2\alpha([t]^n)\le C\ell(t,n)$. For $n<n_2$ this follows from~\eqref{eq:trivial} and Lemma~\ref{lem:sizes}(i).
If $n\ge n_2$ and $\eps>1$, then $t<n^{9/2}$, and the bound is contained in Proposition~\ref{prop:cont}. Of the results of this paper, the proof of that proposition uses only Theorem~\ref{thm:flow}, the bound~\eqref{eq:supersat}, which is deduced from it, and Lemma~\ref{lem:sizes}.
\end{proof}

The constant $c_*$ is small for two reasons: the term $e^{-n/128}$ from Hoeffding's inequality, and the size of $\eta_k$, since Theorem~\ref{cor:B} is used with $k=\lfloor n/C_1\rfloor$, where $C_1\ge4$, and $\gain(0)=\gamma$ is small if $y$ is small ($\gamma\approx0.01$ for $y=e^{-2}$).

\subsection{Proof of Theorem~\ref{thm:exp}}
If $t\ge e^{\theta n}$, then $n^{3/2}t^{-1/3}\le n^{3/2}e^{-\theta n/3}$, and the
upper bound in (i) follows from Theorem~\ref{thm:main} for any $c_\theta<\min(c_*,\theta/3)$. The upper bound in (ii)
follows by letting $t\to\infty$.

For the lower bounds let $\nu=\lfloor qn/2\rfloor$. For $S\subseteq L_{\nu+1}$ at most $n|S|$ elements of $L_\nu$ lie below an element of $S$. The union of $S$ and any set of elements of $L_\nu$ that are not below an element of $S$ is an antichain. So, as in~\cite[Section~8.2]{Ash}, which varies the argument of~\cite[Claim~7.1]{FRT26},
\[
\alpha([t]^n)\ge\sum_{S\subseteq L_{\nu+1}}2^{\ell(t,n)-n|S|}=2^{\ell(t,n)}(1+2^{-n})^{|L_{\nu+1}|}.
\]
Since $\log_2(1+z)\ge z$ for $0\le z\le1$, we get $\log_2\alpha([t]^n)\ge\ell(t,n)+2^{-n}|L_{\nu+1}|$. By Lemma~\ref{lem:sizes}, $|L_{\nu+1}|\ge\ell(t,n)-t^{n-2}\ge(1-C\sqrt n/t)\,\ell(t,n)$, and the lower bound in (ii) follows. For (i) we show more, namely that
\begin{equation}\label{eq:lower}
\log_2\alpha([t]^n)\ge(1+2^{-n-1})\,\ell(t,n)\qquad\text{for all }n,t\ge2 .
\end{equation}
It suffices that $|L_{\nu+1}|\ge\frac12\ell(t,n)$. If $qn$ is odd, then $|L_{\nu+1}|=\ell(t,n)$. Let $qn$ be even and suppose that $|L_{\nu+1}|<\frac12\ell(t,n)$. By log-concavity and symmetry $N_n(\nu\pm i)\le2^{-i}\ell(t,n)$ for all $i\ge0$. Hence $t^n<3\ell(t,n)\le3t^{n-1}$, so $t=2$. But for $t=2$ and even $n$ the ratio $|L_{\nu+1}|/\ell(2,n)$ is $\frac n2/(\frac n2+1)\ge\frac12$, a contradiction. \qed

The statement on $N_3(n,t)$ after~\eqref{eq:MS} follows from Theorem~\ref{thm:exp}(i), since adding $1$ to $\alpha([t]^n)$ changes its binary logarithm by at most $2\cdot2^{-\ell(t,n)}$.

\section{Supersaturation, containers and random subsets}\label{sec:cont}
We prove Theorem~\ref{thm:supersat} and Corollaries~\ref{cor:allt} and~\ref{cor:random}. The random chain and the proof of Corollary~\ref{cor:allt} are those of~\cite[Sections~5 and~6]{FRT26}, with the flow of Theorem~\ref{thm:flow}; in particular~\eqref{eq:forward} is~\cite[Lemma~5.4]{FRT26} and~\eqref{eq:supersat} is~\cite[Lemma~5.5]{FRT26} for the new flow. Counting comparable pairs on a random chain is the method of~\cite[Section~2]{NSS18}. Two changes make the proof of Corollary~\ref{cor:allt} shorter and independent of the other results of~\cite{FRT26}: supersaturation is used for a large $r$, and very large $t$ is left to Theorem~\ref{thm:main}.

\subsection{Comparable pairs on a random chain}
We write $\ell=\ell(t,n)$ and $w=C_1/n$. Let $W$ be the flow of Theorem~\ref{thm:flow}, and let $T$ be the set of elements of rank between $\frac14qn$ and $\frac34qn$. Let $X$ be the random maximal chain that starts at $0$ and moves from $x$ to $x+e_i$ with probability $W_i(x)$. By~\eqref{eq:in} and induction on the rank, $X$ contains a given $x$ with probability $1/N_n(\rk(x))$.

Let $x<y$ and let $r\ge1$ be an integer with $\rk(y)-\rk(x)\ge r$. Suppose that the elements of ranks from $\rk(y)-r$ to $\rk(y)$ lie in $T$. Then
\begin{equation}\label{eq:forward}
\PP(y\in X\mid x\in X)\le r!\,w^r .
\end{equation}
Indeed, let $z$ be the element of $X$ of rank $\rk(y)-r$. There are at most $r!$ ways to go from $z$ to $y$, and each has probability at most $w^r$, whatever $X$ does before $z$.

For $S\subseteq[t]^n$ let $Y_S=\sum_{x\in S\cap X}N_n(\rk(x))$. Then $\EE Y_S=|S|$. Let first $S\subseteq T$, and let $y_1<\dots<y_b$ be the elements of $S\cap X$. The sum of $N_n(\rk(y_i))$ over $1\le i\le b-r$ is at least $Y_S-r\ell$. If we assign its $i$th term to the pair $(y_i,y_{i+r})$, then by~\eqref{eq:forward} a pair $x<y$ in $S$ contributes at most $N_n(\rk(x))\,\PP(x,y\in X)\le r!\,w^r$ to the expectation. Hence
\begin{equation}\label{eq:pairs}
\operatorname{comp}(S)\ge\frac{|S|-r\ell}{r!\,w^r}\qquad\text{for all }S\subseteq T\text{ and }r\ge1 .
\end{equation}
For $A\subseteq T$ let $\Delta(A)$ be the largest number of elements of $A$ that are comparable to, and different from, one element of $A$. It is at least $2\operatorname{comp}(A)/|A|$, so
\begin{equation}\label{eq:supersat}
\Delta(A)\ge\frac{\lambda}{(r+\lambda)\,r!\,w^r}\qquad\text{if }A\subseteq T\text{ and }|A|\ge(r+\lambda)\,\ell,\ \lambda>0 .
\end{equation}

\begin{proof}[Proof of Theorem~\ref{thm:supersat}]
If $|S|>\ell$, then $S$ is not an antichain. So we can remove elements of comparable pairs one at a time, and $\operatorname{comp}(S)\ge|S|-\ell$. This proves the theorem for bounded $n$, and we may assume that $n$ is large in terms of $k$.

Call an element \emph{central} if its rank lies in $[\frac13qn,\frac23qn]$, \emph{low} if its rank is smaller, and \emph{high} if it is larger. For $j\ge\frac13qn$ we have
\begin{equation}\label{eq:ratio3}
N_n(j+1)\le3N_n(j),
\end{equation}
because an element of rank $j+1$ has at least $n/3$ lower neighbours and an element of rank $j$ has at most $n$ upper neighbours. Read backwards, $X$ is a Markov chain that moves from $v+e_i$ to $v$ with probability $W_i(v)N_n(\rk(v)+1)/N_n(\rk(v))$, which is at most $3w$ if $\frac13qn\le\rk(v)\le\frac34qn$. So if $x<y$ and $\rk(y)-\rk(x)\ge k$, then
\begin{equation}\label{eq:twoways}
\PP(y\in X\mid x\in X)\le k!\,w^k\ \text{ if $y$ is central},\qquad \PP(x\in X\mid y\in X)\le k!\,(3w)^k\ \text{ if $x$ is central}.
\end{equation}
The first bound is~\eqref{eq:forward}, and the second is proved in the same way with the element of $X$ of rank $\rk(x)+k$.

Let $\Sigma_i$ be the sum of the $i$ largest layer sizes, and let $N_*$ be the size of the largest layer of low or high elements. An element is determined by its rank and its first $n-1$ coordinates, so $N_*\le2e^{-cn}t^{n-1}\le Ce^{-cn}\sqrt n\,\ell$ by Hoeffding's inequality and Lemma~\ref{lem:sizes}(i). By~\eqref{eq:ratio3} and symmetry the $k$ largest layers have at least $3^{-k}\ell$ elements each. So for large $n$
\begin{equation}\label{eq:Nstar}
2n^kN_*\le\Sigma_k-\Sigma_{k-1}.
\end{equation}

\emph{A weighted count on the chain.} If $S\cap X$ has at least $k$ central elements, we match all but $k$ elements of $S\cap X$ to elements at least $k$ ranks away; by~\eqref{eq:twoways} each such pair lies on $X$ with small probability. If it has fewer, then only the low and high elements can make $Y_S$ exceed $\Sigma_k$. Their layers are exponentially small, so it is enough to count all pairs among them, with a factor $n^{-k}$.

To make this precise, let $Z$ be a sum over some of the pairs $x<y$ in $S\cap X$ with $\rk(y)-\rk(x)\ge k$, which are chosen below. Either $y$ is central and the pair has the weight $N_n(\rk(x))$, or $x$ is central, $y$ is high and the pair has the weight $N_n(\rk(y))$. Let $Z'$ be the sum over all pairs $x<y$ of two low elements of $S\cap X$, with weight $N_n(\rk(y))$, and all pairs $x<y$ of two high elements, with weight $N_n(\rk(x))$. We claim that always
\begin{equation}\label{eq:point}
Y_S-\Sigma_k\le Z+n^{-k}Z' .
\end{equation}

Let $m_1<\dots<m_b$ be the central elements of $S\cap X$. If $b\ge k$, then in $Z$ we take the pairs $(x,m_k)$ for all low $x\in S\cap X$, the pairs $(m_i,m_{i+k})$ for $1\le i\le b-k$, and the pairs $(m_{b-k+1},y)$ for all high $y\in S\cap X$. The ranks in each pair differ by at least $k$. The weights add up to $Y_S-\sum_{i>b-k}N_n(\rk(m_i))\ge Y_S-\Sigma_k$.

If $b<k$, let $Z=0$. The central elements contribute at most $\Sigma_{k-1}$ to $Y_S$. Let $o_1<o_2<\cdots$ be the low elements of $S\cap X$ and $a_j=N_n(\rk(o_j))\le N_*$. The low pairs contribute $\sum_j(j-1)a_j$ to $Z'$. So the $a_j$ with $j\le n^k$ add up to at most $n^kN_*$, and the others to at most $n^{-k}$ times this contribution. The same holds for the high elements, numbered from above. By~\eqref{eq:Nstar} we get $Y_S\le\Sigma_k+n^{-k}Z'$, which proves~\eqref{eq:point}.

\emph{Conclusion.} We have $N_n(\rk(x))\,\PP(x,y\in X)=\PP(y\in X\mid x\in X)$, and the same with $x$ and $y$ exchanged. The weight of a pair in $Z$ depends only on the pair, so by~\eqref{eq:twoways} each pair in $S$ contributes at most $k!\,(3w)^k$ to $\EE Z$, and it contributes at most $1$ to $\EE Z'$. The expectation of~\eqref{eq:point} is
\[
|S|-k\ell\le|S|-\Sigma_k\le\bigl(k!\,(3C_1)^k+1\bigr)\,n^{-k}\operatorname{comp}(S).\qedhere
\]
\end{proof}

For $k=1$ the order of magnitude in Theorem~\ref{thm:supersat} is right, because $\operatorname{comp}(S)\le n(|S|-\ell)$ if $S$ consists of a middle layer and some elements of an adjacent one. For $t=2$ Kleitman~\cite{Kle68} showed that for given $|S|$ the number $\operatorname{comp}(S)$ is smallest for a set whose elements are as close to the middle layer as possible. For $t\ge3$ and large $n$ this is false for some sizes, by Balogh, Pet\v{r}\'{\i}\v{c}kov\'a and Wagner~\cite{BPW20}.

\begin{remark}\label{rem:PZ}
Pohoata and Zakharov~\cite[Theorem~2.1]{PZ24} proved that $\operatorname{comp}(S)\ge bn^a/(a!\,t^a)$ if $|S|\ge a(1+3t/n)\,\ell+b$, for positive integers $a$ and $b$. For $k\ge2$, fixed $t$ and large $n$ this gives the conjecture of Noel, Scott and Sudakov. Let $|S|=k\ell+e$ with $e>0$. If $e\ge7kt\ell/n$, take $a=k$ and $b=\lfloor e/2\rfloor$. If $e<7kt\ell/n$, take $a=k-1$ and $b=\lfloor\ell/2\rfloor$; the result is at least $c\,\ell n^{k-1}\ge c'en^k$, where $c$ and $c'$ depend on $t$ and $k$. For $k=1$ the first case still applies, but the second gives nothing.
\end{remark}

\subsection{Containers}
\begin{proposition}\label{prop:cont}
There are absolute constants $C$ and $n_1$ such that for all $n\ge n_1$ and $2\le t\le n^8$
\[\log_2\alpha([t]^n)\le\Bigl(1+C\,\frac{(\log n)^2}n\Bigr)\,\ell(t,n).\]
\end{proposition}

\begin{proof}
Let $n$ be large and $\ell=\ell(t,n)$. By Lemma~\ref{lem:sizes}(i) and $t\le n^8$ we have
\begin{equation}\label{eq:tnl}
t^n\le C\sqrt n\,t\,\ell\le n^9\ell\qquad\text{and}\qquad \ell\ge n .
\end{equation}

\emph{Fingerprints.} Fix an order of $T$. Given an antichain $I\subseteq T$, start with $A=T$ and $S=\emptyset$. As long as $|A|>(1+\frac1n)\ell$, let $v$ be the first element of $A$ that is comparable to $\Delta(A)$ other elements of $A$. If $v\notin I$, remove $v$ from $A$. If $v\in I$, add $v$ to $S$ and remove from $A$ both $v$ and all elements comparable to $v$.
At the end $I\subseteq S\cup A$, and $A$ is determined by $S$, because the procedure takes the same steps with $S$ in place of $I$. We bound $|S|$. Each step that adds an element to $S$ removes more than $\Delta(A)$ elements from $A$.
\begin{itemize}[leftmargin=1.6em]
\item While $|A|\ge11\ell$, \eqref{eq:supersat} with $r=10$ and $\lambda=1$ gives $\Delta(A)\ge cn^{10}$. By~\eqref{eq:tnl} at most $C\ell/n$ elements are added to $S$ in this phase; this is why we take $r=10$.
\item Let $j\ge0$ be an integer with $2^j<10n$. While $(1+2^j/n)\ell<|A|\le(1+2^{j+1}/n)\ell$, \eqref{eq:supersat} with $r=1$ and $\lambda=2^j/n<10$ gives $\Delta(A)\ge c\,2^j$. Fewer than $2^j\ell/n$ elements are removed in this phase before its last step, so at most $C\ell/n+1\le C\ell/n$ elements are added to $S$. These phases cover the range from $(1+\frac1n)\ell$ to $11\ell$, and there are at most $C\log n$ of them.
\end{itemize}
Together $|S|\le s$ for some $s\le C\ell\log n/n$. In~\cite{FRT26}, where the weights of the flow are of order $\log n/n$, the bound is $C\ell(\log n)^2/n$.

\emph{Counting.} We may take $s\ge\ell/n$. By~\eqref{eq:tnl} the number of sets with at most $s$ elements is at most
\[
\Bigl(\frac{e\,t^n}s\Bigr)^s\le(e\,n^{10})^s\le2^{C\ell(\log n)^2/n}.
\]
Given $S$, there are at most $2^{(1+1/n)\ell}$ antichains $I$, since $S\subseteq I\subseteq S\cup A$ and $|A|\le(1+\frac1n)\ell$. So $T$ contains at most $2^{(1+C(\log n)^2/n)\ell}$ antichains. It remains to
treat the elements outside $T$. An element of a given rank is determined by its first $n-1$ coordinates, and if the rank is outside $[\frac14qn,\frac34qn]$, then their sum differs from its mean $\frac12q(n-1)$ by at least $\frac14qn-\frac12q\ge\frac18qn$. By Hoeffding's inequality and Lemma~\ref{lem:sizes}(i) each layer outside $T$ has at most
$2e^{-cn}t^{n-1}\le\ell/n$ elements. An antichain $I$ meets the random chain $X$ at most once, so $\sum_{x\in I}1/N_n(\rk(x))\le1$, and if $I$ lies outside $T$ it has at most $\ell/n$ elements. As before there are at most $2^{C\ell\log n/n}$ such antichains. Every antichain is the union of one in $T$ and one outside $T$, which gives the proposition.
\end{proof}

\begin{proof}[Proof of Corollary~\ref{cor:allt}]
For $n<n_1$ we have $\log_2\alpha([t]^n)\le2t^{n-1}\le C\ell(t,n)$, as in the proof of Theorem~\ref{thm:main}. Let $n\ge n_1$. For $t\le n^8$ the corollary is Proposition~\ref{prop:cont}. For $t>n^8$ it follows from Theorem~\ref{thm:main}, since then $n^{3/2}t^{-1/3}\le1/n$.
\end{proof}

\subsection{Random subsets}
A \emph{$p$-random} subset of $[t]^n$ contains each element independently with probability $p$. It contains about $p\,\ell(t,n)$ elements of a middle layer, and one asks when this is asymptotically the size of its largest antichain. For $t=2$ Kohayakawa and Kreuter~\cite[Theorem~1]{KK02} determined the size of the largest antichain asymptotically for much smaller $p$, namely $p=n^{-b\sqrt n}$ with $b>0$ fixed. Osthus~\cite[Theorem~1]{Ost00} proved that for $t=2$ the largest antichain has $(1+o(1))\,p\,\ell(2,n)$ elements with high probability if $pn/\log n\to\infty$, and asked whether $pn\to\infty$ is enough. That it is enough, which~\cite{BMT14,CM16} call a conjecture of Osthus, was proved by Balogh, Mycroft and Treglown~\cite{BMT14} and, independently, by Collares and Morris~\cite{CM16}, and by Noel, Scott and Sudakov~\cite{NSS18} for $t=3$. For $t=2$ and constant $p$ close to $1$ Hamm and Kahn~\cite{HK19} showed that with high probability the part of the random set in a middle layer is an antichain of the largest size; Balogh and Krueger~\cite{BK25} proved this for all constant $p>\frac34$, and showed that $\frac34$ is best possible. The flow of Theorem~\ref{thm:flow} gives the asymptotic statement for all $t$ up to an exponential in $n$.

\begin{corollary}\label{cor:random}
There is an absolute constant $c>0$ such that for every $\eps\in(0,1)$ there are $K$ and $n_0$ with the following property. For $n\ge n_0$, $2\le t\le e^{cn}$ and $K/n\le p\le1$, with probability at least $1-\frac1n$, the largest antichain in a $p$-random subset of $[t]^n$ has between $(1-\eps)p\,\ell(t,n)$ and $(1+\eps)p\,\ell(t,n)$ elements.
\end{corollary}

\begin{proof}[Proof of Corollary~\ref{cor:random}]
We use the proof of Proposition~\ref{prop:cont} with fingerprints in two phases, as in~\cite{BMT14} for $t=2$ and in~\cite{NSS18}. In this proof $c$ and $C$ may depend on $\eps$, except in the condition on $t$; the constant $K$ is chosen after them, and $n_0$ last. Let $n$ be large, $\ell=\ell(t,n)$, and let $\mathcal R$ be a $p$-random subset. We have $p\ell\ge K\ell/n\ge n$, since $\ell\ge ct^{n-1}/\sqrt n$. By Chernoff's inequality $\mathcal R$ contains at least $(1-\eps)p\ell$ elements of a middle layer with probability at least $1-e^{-cp\ell}$. This gives the lower bound.

For the upper bound recall that an antichain outside $T$ has at most $\ell/n\le p\ell/K$ elements; the proof of this did not use the bound on $t$. So it suffices to show that $\mathcal R\cap T$ is unlikely to contain an antichain $I$ with at least $(1+\frac\eps2)p\ell$ elements. We run the same procedure for $I$, but stop when $|A|\le(1+\frac\eps4)\ell$. Let $r=\lfloor n/(2C_1)\rfloor$. Then $r!\,w^r\le(rC_1/n)^r\le2^{-r}$. We assume that $t\le2^{r/2}$, which holds if $t\le e^{cn}$ with a small absolute constant $c$ and $n$ is large. Let $S=S_1\cup S_2$, where $S_1$ is the set of elements that are added while $|A|\ge4\ell$. Let $A_1$ be the set $A$ at the end of this phase; it is determined by $S_1$.
\begin{itemize}[leftmargin=1.6em]
\item While $|A|\ge(r+1)\ell$, \eqref{eq:supersat} with this $r$ and $\lambda=1$ gives $\Delta(A)\ge2^r/(r+1)$. As $t^n\le C\sqrt n\,t\,\ell$, at most $Cn^{3/2}2^{-r/2}\ell$ elements are added, and there are at most $\exp(Cn^{5/2}2^{-r/2}\ell)$ possibilities for them, by the bound $(eN/s)^s$ for the number of sets of at most $s$ elements among $N$ and since $t\le2^{r/2}$.
\item While $4\ell\le|A|<(r+1)\ell$, \eqref{eq:supersat} with $r=3$ and $\lambda=1$ gives $\Delta(A)\ge cn^3$. So at most $C\ell/n^2$ elements are added. They belong to a set of at most $(r+1)\ell\le n\ell$ elements that is determined by the earlier ones, so there are at most $e^{C\ell\log n/n^2}$ possibilities for them.
\item In the second phase $|A|<4\ell$, and \eqref{eq:supersat} with $r=1$ and $\lambda=\frac\eps4$ gives $\Delta(A)\ge cn$. So $|S_2|\le C_3\ell/n$ with a constant $C_3$, and $S_2\subseteq A_1$ with $|A_1|\le4\ell$.
\end{itemize}
Together $|S_1|\le C\ell/n^2$, and there are at most $e^{C\ell\log n/n^2}$ choices of $S_1$. If $K$ is large, then $|S|\le\frac\eps8p\ell$. So $\mathcal R$ contains $S$ and at least $(1+\frac{3\eps}8)p\ell$ elements of the final set $A$. For a given $S$ these two events are independent, since $S\cap A=\emptyset$. The first has probability $p^{|S|}$, and the second has probability at most $e^{-c_4p\ell}$ by Chernoff's inequality, since $|A|\le(1+\frac\eps4)\ell$. It remains to sum $p^{|S|}$ over all possible $S$. For given $S_1$ the sum of $p^{|S_2|}$ is at most
\[
\sum_{s\le C_3\ell/n}\binom{4\ell}sp^s\le1+\sum_{1\le s\le C_3\ell/n}\Bigl(\frac{4ep\ell}s\Bigr)^s\le(1+\ell)\,\bigl(Cpn\bigr)^{C_3\ell/n},
\]
where we used that $(a/s)^s$ is increasing in $s$ for $s\le a/e$, and that $C_3\ell/n\le p\ell$ if $K\ge C_3$. Since $pn\ge K$ and $\log(Cx)/x\to0$ as $x\to\infty$, the last expression is at most $e^{c_4p\ell/4}$ if $K$ and $n$ are large, and so is the number of choices of $S_1$. So the probability that $\mathcal R\cap T$ contains such an antichain $I$ is at most $e^{-c_4p\ell/2}$, which is much smaller than $\frac1n$.
\end{proof}

With weights of order $\log n/n$ the second phase would need $p\ge K\log n/n$. The order $1/n$ in Corollary~\ref{cor:random} is best possible. This was shown by Osthus~\cite[Proposition~4]{Ost00} for $t=2$ and by Noel, Scott and Sudakov~\cite{NSS18} for $t=3$, and the construction works for all $t$. Let $p=a/n$ with $a>0$ fixed, and let $\nu=\lfloor qn/2\rfloor$. The elements of $\mathcal R\cap L_\nu$, together with the elements of $\mathcal R\cap L_{\nu+1}$ that have no lower neighbour in $\mathcal R$, form an antichain. Changing one element of $\mathcal R$ changes its size by at most $n+1$, so by McDiarmid's inequality, or Chebyshev's, its size is concentrated around its expectation, because $\ell(t,n)$ is exponentially large in $n$. The expectation is at least $p\,\ell(t,n)+p(1-p)^n|L_{\nu+1}|\ge(1+\frac12e^{-2a})\,p\,\ell(t,n)$ for $n\ge2a$, since $|L_{\nu+1}|\ge\frac12\ell(t,n)$, as shown at the end of Section~\ref{sec:assembly}.

\section{Typical antichains and down-sets}\label{sec:flat}

\subsection{The shape of a typical down-set}

Proposition~\ref{prop:param} bounds the number of down-sets with a large deficit, so for Theorem~\ref{thm:flat} it remains to show that a down-set far from $H$ has a large deficit. For this we need a lower bound for the function $d$ of Section~\ref{sec:assembly}.

\begin{lemma}\label{lem:dlower}
There are absolute constants $c,c_0>0$ and $n_0$ such that for $n\ge n_0$, $t\ge2$ and every real $a$ with $1\le a\le c_0\sqrt n\,t$
\[
|d(j)|\ge\frac{ca}{nt^2}\qquad\text{for all }0\le j\le qn\text{ with }|j-qn/2|\ge a .
\]
\end{lemma}

\begin{proof}
Let $\mu=qn/2$. As $d$ is nonincreasing and changes sign at $\mu$, $|d|$ does not decrease as $j$ moves away from $\mu$. Let $a'\ge a$ be least such that $\mu+a'$ is an integer; then $a'\le a+1\le2a$, and it suffices to prove $|d(\mu\pm a')|\ge ca'/(nt^2)$. If $c_0$ is small, these two ranks lie in $[0,qn]$. We now write $a$ for $a'$; so $1\le a\le2c_0\sqrt n\,t$ and $\mu+a$ is an integer.

Let $\varphi_*(\xi)=\sin(t\xi/2)/(t\sin(\xi/2))$ be the characteristic function of the uniform distribution on $\{0,\dots,q\}$ after centering. For $b\ge\frac12$ such that $\mu-b-\frac12$ is an integer, Fourier inversion gives
\begin{equation}\label{eq:fourier}
N_n(\mu-b+\tfrac12)-N_n(\mu-b-\tfrac12)=\frac{2t^n}\pi\int_0^\pi\varphi_*(\xi)^n\sin(b\xi)\sin(\xi/2)\,d\xi .
\end{equation}
Let $\tfrac12\le b\le3c_0\sqrt n\,t$, and let $A\ge1$ be a constant to be chosen; then we take $c_0\le1/(3A)$ and $n$ large in terms of $A$. We split the integral.

For $0\le\xi\le A/(\sqrt n\,t)$ the integrand is nonnegative, since $b\xi\le1$ and, for large $n$, $\xi\le2\pi/t$. For $\xi\le1/(\sqrt n\,t)$ we have $\varphi_*(\xi)\ge1-\xi^2t^2/24$, so $\varphi_*(\xi)^n\ge c$, and this part of the integral is at least $c\int_0^{1/(\sqrt nt)}b\xi^2d\xi\ge c_2b(\sqrt n\,t)^{-3}$, where $c_2$ does not
depend on $A$. For $A/(\sqrt n\,t)\le\xi\le1/q$ we have $|\varphi_*(\xi)|^n\le e^{-cnt^2\xi^2}$ by~\eqref{eq:phi}, and this part is at most $\int_{A/(\sqrt nt)}^\infty b\xi^2e^{-cnt^2\xi^2}d\xi\le\frac14c_2b(\sqrt n\,t)^{-3}$ in absolute value if $A$ is large. For $1/q\le\xi\le\pi$ we have
$|\varphi_*(\xi)|^n\le e^{-c(n-4)}(C/(q\xi))^4$ by~\eqref{eq:phi}, and this part is at most $Ce^{-cn}b\,t^{-3}\le\frac14c_2b(\sqrt n\,t)^{-3}$ for large $n$. Altogether the left-hand side of~\eqref{eq:fourier} is at least $cbt^n(\sqrt n\,t)^{-3}$.

By Lemma~\ref{lem:sizes}(i), $N_n(j)\le Ct^{n-1}/\sqrt n$. For $j=\mu-a$ we use~\eqref{eq:fourier} with $b=a+\frac12$ and get $d(j)\ge cb/(nt^2)$. For $j=\mu+a$ the symmetry of $N_n$ gives
\[
|d(j)|=\frac{N_n(\mu-a+1)-N_n(\mu-a)}{N_n(\mu-a)},
\]
and we use~\eqref{eq:fourier} with $b=a-\frac12\ge\frac a2$.
\end{proof}

\begin{proof}[Proof of Theorem~\ref{thm:flat}]
Let $\eps$, $\delta$ and $K$ be as in Section~\ref{sec:choice}. For $\rho>1$ the probability is $0$, so let $\rho\le1$. As $\rho\ge C\,E(n,t)^{1/2}$ with $C$ large, we may then assume that $n$ is large and $\eps\le1$, and
that $\rho\ge\rho^2\ge C'(e^{-c_*n}+\eps)$ for a large constant $C'$, which is chosen after the constants $c_3$ and $c_4$ below. Let $F$ be a down-set of $[t]^n$ with $|F\triangle H|\ge\rho t^n$. We use the notation of~\eqref{eq:Fz}, and let $H_2$ be the lower half of $[t_2]^n$.

\emph{The translates are far from $H_2$.} Let $z\in[R]^n$. The set $F_z$ coincides with $z+F$ on $z+[t]^n$. On $z+[t]^n$ the sets $z+H$ and $H_2$ are given by the conditions $\rk(v)\le\frac12(t-1)n+\rk(z)$ and $\rk(v)\le\frac12(t_2-1)n$. Both thresholds lie between $\frac12(t-1)n$ and
$\frac12(t-1)n+n(t_2-t)$, so the two sets differ in at most $(n(t_2-t)+1)\,\ell(t_2,n)$ elements. By~\eqref{eq:t2}, Lemma~\ref{lem:sizes}(i) and Lemma~\ref{lem:choice} this is at most $C\eps t^n$. Hence
\[
|F_z\triangle H_2|\ge|F\triangle H|-C\eps t^n\ge\tfrac12\rho\,t^n .
\]

\emph{Their deficit is large.} Let $a=c_3\rho\sqrt n\,t$ with a small constant $c_3\le c_0$. We have $a\ge1$, because $\rho^2\ge C'\eps=C'n^{3/2}t^{-1/3}$ and $\rho\le1$ imply $\rho\sqrt n\,t\ge\rho^2\sqrt n\,t\ge c_3^{-1}$. By Lemma~\ref{lem:sizes}(i) at most $(2a+1)\ell(t_2,n)\le\frac14\rho t^n$ elements of $[t_2]^n$ have rank within distance $a$ of $\frac12(t_2-1)n$, if $c_3$ is small. So
$F_z\triangle H_2$ has at least $\frac14\rho t^n$ elements at a larger distance, and Lemma~\ref{lem:dlower} for $[t_2]^n$ gives
\[
\defi(F_z)\ge\frac{\rho t^n}4\cdot\frac{ca}{nt_2^2}\ge\frac{c\rho^2t^{n-1}}{\sqrt n}\ge c_4\rho^2\ell(t,n).
\]
This holds for all $z$, so $\adefi(F)\ge c_4\rho^2\ell(t,n)$.

\emph{Conclusion.} By Proposition~\ref{prop:param} with $Y=e^2$ and $y=1$, and Lemma~\ref{lem:choice}, the number of such $F$ is at most
\[
2^{(1+C(e^{-c_*n}+\eps)-c_4\rho^2)\ell(t,n)} .
\]
There are at least $2^{\ell(t,n)}$ down-sets in total, and $C(e^{-c_*n}+\eps)\le\frac12c_4\rho^2$ if $C'$ is large. So the probability is at most
$2^{-c_4\rho^2\ell(t,n)/2}$.

For the last statement let $t\ge e^{\theta n}$ and $\rho=C\,E(n,t)^{1/2}$. Then $\rho\le e^{-c_\theta n}$ for large $n$. Since $\rho^2\ge E(n,t)\ge t^{-1/3}$ and $\ell(t,n)\ge ct^{n-1}/\sqrt n$, we have $c\rho^2\ell(t,n)\ge\sqrt{\ell(t,n)}$ for large $n$.
\end{proof}

\begin{remark}
For large $n$ and $CE(n,t)^{1/2}\le\rho\le c$ the exponent $\rho^2$ is of the right order. Indeed, the integral in~\eqref{eq:fourier} is at most $\int_0^\pi|\varphi_*(\xi)|^nb\xi^2d\xi\le Cb(\sqrt n\,t)^{-3}$ in absolute value, by~\eqref{eq:phi}, and summing over $b\le C\rho\sqrt n\,t$ gives
$N_n(j)\ge(1-C\rho^2)\,\ell(t,n)$ when $\frac12qn-j$ is about $C\rho\sqrt n\,t$. The $2^{N_n(j)}$ down-sets that lie between $\{\rk<j\}$ and $\{\rk\le j\}$ differ from $H$ in at least $\rho t^n$ elements, and by Theorem~\ref{thm:main} the total number of down-sets is at most $2^{(1+C\rho^2)\ell(t,n)}$.
\end{remark}

\subsection{The size of a typical antichain}\label{sec:size}
We first compare Theorem~\ref{thm:size} with earlier results. For all $n,t,k\ge2$ Falgas-Ravry, R\"aty and Tomon~\cite[Theorem~2.2]{FRT26} proved that at most $2^{O((\log k/k)\,\ell(t,n))}$ antichains of $[t]^n$ have at most $\ell(t,n)/k$ elements, which is the upper bound in (ii) up to a constant factor in the exponent. For $t=2$ Korshunov~\cite{Kor81} showed that almost all antichains have $(\frac12+o(1))\,\ell(2,n)$ elements (see~\cite[\S1.2]{Kor03}), and Korshunov and Shmulevich~\cite[Theorems~1 and~2]{KS02} counted, within a class that contains almost all antichains, those of a given size close to $\frac12\ell(2,n)$ (see also~\cite[Theorems~1.3 and~1.4]{Kor03} and~\cite[\S1]{JMP26}). Jenssen, Malekshahian and Park~\cite{JMP26} proved much more precise results for all sizes $\beta\,\ell(2,n)$ with $\beta$ bounded away from $0$, and Balogh, Mycroft and Treglown~\cite[Proposition~3]{BMT14} counted sparser antichains.

The antichain that generates a down-set $F$ is $\max F$, so $\sum_Iy^{|I|}=\sum_Fy^{|\max F|}$, where $I$ runs over the antichains of $[t]^n$.

\begin{lemma}\label{lem:weighted}
For every $Y\ge1$ there are $c_Y,C_Y>0$ such that for all $n,t\ge2$ and $1/Y\le y\le Y$
\[
\sum_Iy^{|I|}\le(1+y)^{(1+C_YE_Y(n,t))\,\ell(t,n)},\qquad\text{where }E_Y(n,t)=e^{-c_Yn}+n^{3/2}t^{-1/3} .
\]
For $Y=e^2$ we can take $E_Y(n,t)=E(n,t)$.
\end{lemma}

\begin{proof}
Let $c_Y$ and $n_0$ be the constants of Proposition~\ref{prop:param}, and let $\eps$ be as in Section~\ref{sec:choice}. If $n\ge\max(n_0,16)$ and $\eps\le1$, the lemma is the case $\Lambda=0$ of Proposition~\ref{prop:param}, by Lemma~\ref{lem:choice}. Otherwise $E_Y(n,t)\ge c$ with $c$ depending on $Y$. Every antichain has at most $\ell(t,n)$ elements, so the sum is at most $Y^{\ell(t,n)}\alpha([t]^n)$, and $\log_2\alpha([t]^n)\le C\ell(t,n)$ by Corollary~\ref{cor:allt}.
\end{proof}

\begin{proof}[Proof of Theorem~\ref{thm:size}]
Let $\ell=\ell(t,n)$. (i) For $\rho>\frac12$ the probability is $0$, because $0\le|I|\le\ell$. Let $\rho\le\frac12$ and $y=e^{4\rho}\le e^2$. There are at least $2^\ell$ antichains, so by Markov's inequality and Lemma~\ref{lem:weighted}
\[
\PP\bigl(|I|\ge(\tfrac12+\rho)\ell\bigr)\le2^{-\ell}y^{-(\frac12+\rho)\ell}\sum_Iy^{|I|}\le\Bigl(\frac{1+y}2\,y^{-\frac12-\rho}\Bigr)^{\ell}e^{CE(n,t)\ell} .
\]
Here $\frac{1+y}2y^{-1/2}=\cosh(2\rho)\le e^{2\rho^2}$ and $y^{-\rho}=e^{-4\rho^2}$. So if $\rho\ge C'E(n,t)^{1/2}$ with $C'$ large, then the probability is at most
\[
e^{-2\rho^2\ell+CE(n,t)\ell}\le e^{-\rho^2\ell} .
\]
 The same argument with $y=e^{-4\rho}$ bounds $\PP(|I|\le(\frac12-\rho)\ell)$. Since $E(n,t)\ge n^{3/2}t^{-1/3}$ and $\ell\ge ct^{n-1}/\sqrt n$, we have $E(n,t)\ell\ge c$, and we may take $C'$ so large that $\rho^2\ell\ge2$. Then the sum of the two bounds is at most $2e^{-\rho^2\ell}\le2^{-c\rho^2\ell}$.

(ii) Let $\beta=s/\ell$ and $y=\beta/(1-\beta)$, which lies in $[1/Y,Y]$ for $Y=1/\theta$. The number of antichains with $s$ elements is at most
\[
y^{-s}\sum_Iy^{|I|}\le\bigl(y^{-\beta}(1+y)\bigr)^{\ell}(1+y)^{CE_Y(n,t)\ell}=2^{\mathcal H(\beta)\ell}(1+y)^{CE_Y(n,t)\ell} ,
\]
and $E_Y(n,t)\le e^{-cn}$ for large $n$, where $c$ and $C$ depend on $\theta$. On the other hand it is at least $\binom\ell s\ge2^{\mathcal H(\beta)\ell}/(\ell+1)$, since every subset of a middle layer is an antichain, and $\log_2(\ell+1)/\ell\le e^{-cn}$ for large $n$.
\end{proof}

\section{Symmetric chain decompositions}\label{sec:scd}
A \emph{symmetric chain decomposition} of $[t]^n$ is a partition into chains,
each of which takes one element from every layer between ranks $j$ and $(t-1)n-j$, for some $j$. Tomon~\cite{Tom25} observed that there are at most $n^{t^n}$ of them, and proved that there are
$(\frac n{2e}+o(n))^{2^n}$ for $t=2$, and, uniformly in $t$, at least $n^{(1-o(1))t^n}$ for large $n$~\cite[Theorems~1.1 and~1.2]{Tom25}, where the $o(1)$ term comes from the logarithm in the
weights of the flow. With Theorem~\ref{thm:flow} the same argument determines the number up to a factor $C^{t^n}$ for every $t$.

\begin{corollary}\label{cor:scd}
There is an absolute constant $c>0$ such that for all $n,t\ge2$ the number of symmetric chain decompositions of $[t]^n$ is at least $(cn)^{t^n}$.
\end{corollary}

\begin{proof}[Proof of Corollary~\ref{cor:scd}]
We follow~\cite[Section~4]{Tom25}. For small $n$ the claim holds with $c$ small, since symmetric chain decompositions exist~\cite{dBvETK51}. Let $n$ be large, and let $W$ be the flow of Theorem~\ref{thm:flow}. We build
a symmetric chain decomposition from the middle outwards. Suppose that the layers of ranks $j+1,\dots,qn-j-1$, where $j+1\le qn/2$, are already decomposed into symmetric chains. The chains define a bijection between $L_{j+1}$ and $L_{qn-j-1}$. Identify these
two layers along the bijection to obtain a poset with three levels, $L_j$, the glued level $G$ and $L_{qn-j}$. Every decomposition of this poset into chains of three elements and single elements of $G$ extends the given one.

\emph{One step.} The number of these decompositions is estimated in~\cite[Lemma~4.2]{Tom25}, with an idea that Tomon attributes to Griggs~\cite{Gri77}; we repeat the short argument. Let $\lambda=|L_j|/|G|$, which is at most $1$ since $N_n$ is unimodal and symmetric. For two consecutive layers $L$ and $L'$ let $W_{L,L'}$ be the matrix of the weights of $W$ on the edges between them. We index the columns of $W_{L_j,L_{j+1}}$ and the rows of $W_{L_{qn-j-1},L_{qn-j}}$ by $G$. Consider the square matrix
\[
\begin{pmatrix}W_{L_j,L_{j+1}}&0\\(1-\lambda)I&\lambda W_{L_{qn-j-1},L_{qn-j}}\end{pmatrix}
\]
with rows indexed by $L_j\cup G$ and columns by $G\cup L_{qn-j}$. By~\eqref{eq:out} and~\eqref{eq:in} it is doubly stochastic. Its order is $|L_j|+|L_{j+1}|$, so by
van der Waerden's conjecture, proved by Falikman~\cite[Theorem~1]{Fal81} and Egorychev~\cite[Theorem~1]{Ego81} and stated in the form that we need in~\cite[Theorem~3.1]{Tom25}, its permanent is at least $e^{-|L_j|-|L_{j+1}|}$. Each nonzero term of the permanent corresponds to a different decomposition, and is at most $w^{2|L_j|}$, where $w$ is the largest weight of $W$ on the edges between $L_j$ and $L_{j+1}$ and between $L_{qn-j-1}$ and $L_{qn-j}$. So there are at least
\[
w^{-2|L_j|}e^{-|L_j|-|L_{j+1}|}
\]
decompositions. (If $qn$ is odd, we start with a perfect matching between the two middle layers; it exists because $W$ is doubly stochastic there.)

\emph{All steps.} The final decomposition determines the choice in each step, so the numbers of choices multiply. We have $w\le C/n$ if $j\ge\frac14qn$, and $w\le1$ always. The exponents $|L_j|+|L_{j+1}|$ of the steps add up to at most $t^n$. By Hoeffding's
inequality at most $2e^{-cn}t^n$ elements have rank outside $[\frac14qn,\frac34qn]$, and by Lemma~\ref{lem:sizes}(i) the middle layers have at most $Ct^n/\sqrt n$ elements. So the exponents $2|L_j|$ of the steps with $j\ge\frac14qn$ add up to at least
$(1-C/\sqrt n)t^n$, and the number of symmetric chain decompositions is at least
\[
\Bigl(\frac nC\Bigr)^{(1-C/\sqrt n)t^n}e^{-t^n}\ge(cn)^{t^n},
\]
because $n^{C/\sqrt n}$ is bounded.
\end{proof}

\section{Concluding remarks}\label{sec:concl}

\subsection{\texorpdfstring{Between $n/\mathrm{polylog}\,n$ and $e^{o(n)}$}{Between n/polylog n and exp(o(n))}}\label{sec:middle}
The form $\log_2\alpha([t]^n)=(1+2^{-\Theta(n)})\,\ell(t,n)$ was known for $t\le n/(C_0(\log n)^4)$~\cite{Kor81,JPS,Ash}, where for $t\ge4$ this rests on the preprint~\cite{Ash}, and is proved here for $t\ge e^{\theta n}$. For all $t$ it is the result of Aquila~\cite{Aqu} quoted in the introduction. This section explains why our own method does not give it for the values of $t$ in between. Three losses in Proposition~\ref{prop:param}
limit the range of $t$: enlarging the grid costs $n\delta$, replacing the flow by constant weights in cubes costs $n/(\delta K)$, and the error terms $Ckm^{n-2}$ of Theorem~\ref{cor:B} in the crossed cubes cost $n^{5/2}K/t$. The first two are both small only if there are many cubes, and the third only if the cubes are large. The product of the three is $n^{9/2}/t$ for every choice of $\delta$ and $K$, so for $t$ polynomial in $n$ the method gives no more than a power of $n$. In Corollary~\ref{cor:allt} the loss comes from the number of fingerprints.

The flux itself is not the obstacle. If one multiplies the weights that leave each element of rank $j$ by $\ell(t,n)/N_n(j)$, then by~\eqref{eq:out} and~\eqref{eq:in} the same weight $\ell(t,n)/N_n(j)$ enters and leaves every element of rank $j$ other than the top and the bottom one. So with these weights every down-set except $\emptyset$ and $[t]^n$ has flux exactly $\ell(t,n)$. The loss comes from counting the pieces of a down-set in different cubes independently of each other. For smaller $t$ a proof along our lines would have to use how they fit together, and we do not know how to do this.

\subsection{\texorpdfstring{The limit $t\to\infty$}{The limit of large t}}\label{sec:limit}
Let $n$ be fixed. The ratio $\ell(t,n)/t^{n-1}$ tends to $f_n$ as $t\to\infty$, because $\ell(t,n)/t^{n-1}$ is, up to $O(1/t)$, a Riemann sum for this density. The limit $\lambda_n$ in~\eqref{eq:growth} also exists. For $n=2$ and $n=3$ this follows from the formulas $\alpha([t]^2)=\binom{2t}t$ and
MacMahon's product~\cite[Section~495]{MacM} (see~\cite[(3)]{MS14}), and for $n\ge4$ it follows from Sheffield's large deviations principle~\cite{She05} in the form of~\cite[Theorem~8.5]{Lam21}, as noted by Kalita and Rolen~\cite[(4.1)]{KR}, who study partitions weighted by volume. So~\eqref{eq:growth} is Theorem~\ref{thm:exp}(ii).

The height functions of these partitions are the discrete surfaces of a model of Linde, Moore and Nordahl~\cite{LMN01}, and their entropy as a function of the slope is, up to sign, the surface tension; Lammers~\cite{Lam21} gave a new proof that it is strictly convex. Theorem~\ref{cor:B} also gives an explicit upper bound for the entropy of these surfaces at every slope. Let $p_1,\dots,p_n\ge0$ and $3\le k\le n$, and let $\bar p$ be the mean of the $k$ smallest $p_i$. By Theorem~\ref{cor:B}, with $y=1$ and weights $1/k$ on the corresponding $k$ directions, the number of down-sets $F$ of $[m]^n$ with $P_i(F)\le p_im^{n-1}$ for all $i$ is at most $2^{(1+\eta_k)\bar p\,m^{n-1}+Ckm^{n-2}}$. So as $m\to\infty$ their entropy per $m^{n-1}$ is at most $(1+\eta_k)\bar p$, in bits, for every $k$.

In low dimension $\lambda_n$ and $f_n$ are not close: $\lambda_2/f_2=2$ and $\lambda_3/f_3=2(3\log_23-4)\approx1.51$. For $n=4$ the simulations in~\cite{WMDB02} give an entropy $s_4\approx0.145$ per tile, in natural units. The boundary of a down-set of $[t]^4$ consists of about $4t^3$ tiles, and $f_4=\frac23$, so this corresponds to $\lambda_4/f_4=6s_4/\log2\approx1.26$, with an error of about $0.03$.

The lower bound in Theorem~\ref{thm:exp}(ii) is $2^{-n}$. Our upper bound has a much worse constant in the exponent: with our choice of $c_*$ it is never better than about $2^{-0.0026n}$, and even with $Y=1$ in Proposition~\ref{prop:param} the term $e^{-n/128}$ would remain. We do not know the true rate.

\subsection{Flat limit shapes}\label{sec:shape}
For fixed $n\ge3$, a random down-set of $[t]^n$, scaled by $1/t$, concentrates as $t\to\infty$ around a unique limit shape in $[0,1]^n$. This follows from results of Sheffield~\cite{She05} and Lammers~\cite[Theorems~8.6 and~9.1]{Lam21}; see~\cite[Section~4]{KR} for the box. If $C$ is the constant in the condition of Theorem~\ref{thm:flat}, then with $\rho=2Ce^{-c_*n/2}$ and $t\to\infty$ the theorem shows that the limit shape
differs from the lower half of the cube in volume at most $2Ce^{-c_*n/2}$. This is an approximate statement for large $n$. It gives no information for small $n$, in particular for $n=4$, and for no $n$ does it show that the limit shape is exactly the lower half. Is there an $n\ge4$ for which this is the case?

For $n=2$ this is true, since the boundary is a random lattice path, and for $n=3$ it is false, by a theorem of Cohn, Larsen and Propp~\cite{CLP98} on boxed plane partitions. For $n=4$ Linde, Moore and Nordahl~\cite{LMN01} found in simulations that the region that is not frozen seems to be an octahedron, and conjectured this (see~\cite[Section~II.C]{WMDB02}). This would be consistent with a flat limit shape: the boundary of the lower half is then the section $\{x_1+\dots+x_4=2\}$ of the cube, which is an octahedron. That the entropy is moreover spread uniformly in it, so that the limit shape is flat, was conjectured by Destainville and Mosseri and, independently, by Propp (unpublished; see~\cite{WMDB02}).
The simulations of Widom, Mosseri, Destainville and Bailly~\cite{WMDB02} support this, and they expect the same in higher dimensions. We do not prove any of these conjectures: Theorem~\ref{thm:flat} says nothing about the shape of the region that is not frozen or about uniform entropy inside it, and nothing at all for $n=4$. As far as we know they remain open.

A different limit was studied by Destainville, Widom, Mosseri and Bailly~\cite{DWMB05,WDMB05}. Tilings by $d$-dimensional rhombohedra with $D$ edge directions are said to have dimension $d$ and codimension $D-d$; the boundaries of the down-sets of $[t]^n$ correspond to $d=n-1$ and $D=n$, so to codimension $1$. Their main results concern $d=2$ and $D\to\infty$. In~\cite{DWMB05} they develop a mean-field theory for free boundary conditions. In~\cite[Section~3 and Appendices~A and~B]{WDMB05} they show, by a variational argument whose presentation they call heuristic but say can be made rigorous, that for tilings of a $2D$-gon the influence of the fixed boundary disappears in this limit: the entropy per tile has the same limit as for free boundary conditions, and the local entropy per tile approaches this limit almost everywhere. In this sense these tilings become flat. So there the codimension grows and the dimension is fixed; here the codimension is $1$ and the dimension grows. Neither result implies the other, and the two families share only the case $D=n=3$ of boxed plane partitions, where the limit shape is not flat. In our limit the influence of the boundary on the entropy does not disappear. The boundary of a down-set has about $nt^{n-1}$ tiles, so its entropy is about $\lambda_n/n$ bits per tile, and $\lambda_n\to0$ as $n\to\infty$, while without a boundary constraint and with equal tile fractions the entropy is at least $1/n$ bits per tile~\cite[Section~5.3]{DWMB05}.

Flatness depends on the model: the limit shape of a set of random points in $[0,1]^d$ conditioned to be an antichain was
recently found by Elvey Price and Park~\cite{EPP}, and it is not flat for $d\ge3$. A related flatness result, for Lipschitz functions and homomorphisms on high-dimensional tori, is due to Peled~\cite{Pel17}.

\subsection{Formalization}\label{sec:lean}
The following statements have been formalized in Lean~4 with Mathlib, by a partly different proof: both parts of Theorem~\ref{thm:exp}; Theorem~\ref{thm:B} with an additional factor $\log_2(m+1)$ in $J(k,m)$; and a weaker form of Theorem~\ref{thm:main}, with $n^{3/2}(\log t/t)^{1/5}$ in place of $n^{3/2}t^{-1/3}$. The formal proof does not rely on any result of~\cite{FRT26}. It uses three estimates for layer sizes (one for the second differences of $\log N_n$, and an upper and a lower bound for $N_n$). They come from earlier formalizations of parts of~\cite{Ash} and of related unpublished work of the author, and their full proofs are included in the files. It
contains a version of Theorem~\ref{thm:flow} for $t\ge3$ and a narrower range of ranks around the middle. The other results of this paper, in particular Theorem~\ref{thm:main} as stated, Theorem~\ref{thm:flow} in the full range, Theorems~\ref{thm:flat}, \ref{thm:size}, \ref{cor:B} and~\ref{thm:supersat} and the corollaries, have not been formalized. The files are included as ancillary files.

\subsection*{Acknowledgements}
The author proposed ideas, chose the directions and guided the work. An AI system (Claude, Anthropic) worked out the detailed
arguments and proofs, did the computations and drafted the text. The proofs have not been checked in full by a human expert.
The author takes full responsibility for the content.

The author thanks Nicolas Destainville for a question about Section~\ref{sec:shape} of the first version, which led to the clarifications there, and for pointing out the papers~\cite{DWMB05,WDMB05}.

\end{document}